\documentclass[12pt,a4paper]{article}

\usepackage[a4paper,margin=1in,footskip=10mm]{geometry}
\usepackage[T1]{fontenc}
\usepackage{mathptmx}
\usepackage{courier}
\usepackage{amsmath,amssymb,amsthm,mathtools}
\usepackage{microtype}
\usepackage{booktabs}
\usepackage{enumitem}
\usepackage{needspace}
\usepackage{xcolor}
\usepackage{tikz}
\usepackage[numbers,sort&compress]{natbib}
\usepackage[colorlinks=true,linkcolor=blue!55!black,
  citecolor=blue!55!black,urlcolor=blue!55!black]{hyperref}

\makeatletter
\renewcommand{\section}{\@startsection{section}{1}{\z@}%
  {-2.3ex \@plus -.5ex \@minus -.2ex}%
  {1.2ex \@plus .2ex}{\normalfont\normalsize\bfseries}}
\renewcommand{\subsection}{\@startsection{subsection}{2}{\z@}%
  {-1.8ex \@plus -.4ex \@minus -.2ex}%
  {.8ex \@plus .2ex}{\normalfont\normalsize\bfseries}}
\renewcommand{\l@section}[2]{\@dottedtocline{1}{0em}{1.8em}{#1}{#2}}
\makeatother
\renewenvironment{abstract}
  {\par\medskip\noindent\textbf{Abstract}\par\smallskip
   \begingroup\small\noindent}
  {\par\endgroup\medskip}

\newtheorem{theorem}{Theorem}[section]
\numberwithin{equation}{section}
\newtheorem{lemma}[theorem]{Lemma}
\newtheorem{proposition}[theorem]{Proposition}
\newtheorem{corollary}[theorem]{Corollary}
\newtheorem{conjecture}[theorem]{Conjecture}
\theoremstyle{definition}

\theoremstyle{remark}
\newtheorem{remark}[theorem]{Remark}

\newcommand{\Sn}{\mathfrak S_n}

\newcommand{\En}{\mathcal E_n}

\newcommand{\Des}{\operatorname{Des}}
\newcommand{\des}{\operatorname{des}}
\newcommand{\maj}{\operatorname{maj}}
\newcommand{\inv}{\operatorname{inv}}
\newcommand{\stat}{\operatorname{stat}}
\newcommand{\ind}{\mathbf 1}

\newcommand{\qbinom}[2]{\genfrac{[}{]}{0pt}{}{#1}{#2}_q}
\newcommand{\multiset}[1]{\mathopen{\{\!\{}#1\mathclose{\}\!\}}}

\newif\ifadditionalrevisions
\additionalrevisionstrue
\newcommand{\rev}[1]{{\ifadditionalrevisions\color{red!75!black}\fi#1}}

\newcommand{\AuthorOne}{Teresa Xueshan Li}
\newcommand{\AuthorTwo}{Yong Zheng}

\newcommand{\EmailOne}{pmgb@swu.edu.cn}
\newcommand{\EmailTwo}{zy00001@email.swu.edu.cn}
\newcommand{\SharedAffiliation}{School of Mathematics and Statistics\\
  Southwest University\\
  Chongqing, 400715, PR China}

\hypersetup{
  pdftitle={Graphical Descent--Maj--Inv Distributions: Classification and q-Hit Polynomials},
  pdfauthor={\AuthorOne; \AuthorTwo},
  pdfsubject={A classification of relation-indexed permutation statistics},
  pdfkeywords={graphical descent, graphical major index, Mahonian statistic, Carlitz insertion, q-hit polynomial, rook equivalence}
}

\begin{document}

\thispagestyle{plain}
\begin{center}
  {\fontsize{17}{21}\selectfont\bfseries
   Graphical Descent--Maj--Inv Distributions:\\[2pt]
   Classification and $q$-Hit Polynomials\par}
  \vspace{12pt}
  {\large\AuthorOne\ and \AuthorTwo\par}
  \vspace{6pt}
  {\small\SharedAffiliation\par}
  \vspace{8pt}
  {\small Emails:
   \href{mailto:\EmailOne}{\texttt{\EmailOne}},
   \href{mailto:\EmailTwo}{\texttt{\EmailTwo}}\par}
   
\end{center}

\begin{abstract}
Let $U$ be a subrelation of the natural strict order $>$ on $[n]$ such
that $>$ is a $\kappa$-extension of $U$ in the sense of Kasraoui, and
put $\overline U:={>}\setminus U$.  Kasraoui proved that the statistic
$\stat_U:=\maj_U+\inv_{\overline U}$ is Mahonian on $\mathfrak S_n$.
In this paper, we classify its joint distribution with the graphical
descent number $\des_U$.  We say that two such relations $U$ and $V$
are equivalent if the bistatistics $(\des_U,\stat_U)$ and
$(\des_V,\stat_V)$ are equidistributed on $\mathfrak S_n$.  We show
that each equivalence class contains a unique canonical relation
$V_{n,S}$, indexed by a subset
$S\subseteq\{2,\ldots,n\}$; consequently there are $2^{n-1}$
equivalence classes.  A recursive Carlitz-type insertion bijection
constructs a canonical representative for each $U$; the least
$q$-degrees at fixed descent number establish its uniqueness.
A direct barred-permutation argument gives a generalized Carlitz
identity and a complete invariant in terms of the threshold data.
Through an explicit bijection from threshold relations to top-justified
boards in the strict upper triangle, we identify equivalence of the
joint distributions with rook equivalence.  Under this bijection,
the complete invariant is the root multiset of the factorial rook
polynomial, shifted by $1$.  We also construct a Ferrers board from
the same row lengths and express the joint distribution as its
Garsia--Remmel $q$-hit polynomial.
Known results on $q$-hit numbers then give symmetry and unimodality
in $q$ at fixed descent number, and real-rootedness in $t$ for each
fixed $q>0$.  
\end{abstract}

{\small
\par}

\medskip
\begingroup
\small
\hypersetup{linkcolor=black}
\tableofcontents
\endgroup
\clearpage

\section{Introduction}

For a positive integer $n$, write $[n]=\{1,\ldots,n\}$ and let
$\Sn$ be the symmetric group on $[n]$.  We take $[0]=\varnothing$
and let $\mathfrak S_0$ consist of the empty permutation.  For
$\pi=\pi_1\cdots\pi_n\in\Sn$, its descent set, descent number, major
index, and inversion number are
\begin{align*}
 \Des(\pi)&=\{i\in[n-1]:\pi_i>\pi_{i+1}\},&
 \des(\pi)&=|\Des(\pi)|,\\
 \maj(\pi)&=\sum_{i\in\Des(\pi)}i,&
 \inv(\pi)&=\#\{(i,j):i<j,\ \pi_i>\pi_j\}.
\end{align*}
A statistic on $\Sn$ is called \emph{Mahonian} if it has the
same distribution as $\inv$.
MacMahon's equidistribution of $\maj$ and $\inv$
\cite{MacMahon1915} initiated the study of Mahonian statistics, while
the joint distribution of $\des$ and $\maj$ became a basic
Euler--Mahonian model.  Carlitz's identity and insertion procedure
\cite{Carlitz1975} give a recursive description of this joint
distribution and will serve as the model for our bijections.

Foata and Zeilberger extended these statistics to arbitrary relations
\cite{FoataZeilberger1996}.  Let $U$ be a relation on $[n]$, that is, a
subset of $[n]\times[n]$, and write $x\,U\,y$ when $(x,y)\in U$.  An
index $i\in[n-1]$ is a \emph{$U$-descent position} of $\pi$ if
$\pi_i\,U\,\pi_{i+1}$, and a pair $(i,j)$ with $i<j$ is a
\emph{$U$-inversion} if $\pi_i\,U\,\pi_j$.  The corresponding
$U$-descent set, $U$-descent number, $U$-major index, and $U$-inversion
number are
\begin{align*}
 \Des_U(\pi)&=\{i\in[n-1]:\pi_i\,U\,\pi_{i+1}\},&
 \des_U(\pi)&=|\Des_U(\pi)|,\\
 \maj_U(\pi)&=\sum_{i\in\Des_U(\pi)}i,&
 \inv_U(\pi)&=\#\{(i,j):i<j,\ \pi_i\,U\,\pi_j\}.
\end{align*}
Following Foata and Zeilberger, we also call these the graphical
descent set, graphical descent number, graphical major index, and
graphical inversion number associated with $U$.  The classical
statistics are recovered from the natural strict order
\[
 {>}=\{(x,y)\in[n]\times[n]:x>y\}.
\]
Kasraoui \cite{Kasraoui2009} classified the sums of a graphical major
index and a graphical inversion number that are Mahonian on every
rearrangement class.  In his terminology, a relation $S$ is a
\emph{$\kappa$-extension} of $U$ if $U\subseteq S$ and, for all
$x,y,z\in[n]$,
\[
 (x,y)\in U\ \text{ and }\ (z,y)\notin U
 \quad\Longrightarrow\quad
 (x,z)\in S\ \text{ and }\ (z,x)\notin S.
\]
We focus on the subrelations $U$ of $>$ for which $>$ is a
$\kappa$-extension of $U$, and denote the set of such relations by $\En$.  In this
case the defining condition is equivalent to the simple closure rule
\begin{equation}\label{eq:upward-closed}
 x\,U\,y\text{ and }z>x\quad\Longrightarrow\quad z\,U\,y.
\end{equation}
For $U\in\En$, put $\overline U:={>}\setminus U$ and
\[
 \stat_U:=\maj_U+\inv_{\overline U}.
\]
We also refer to the $\overline U$-inversions as the complementary
$U$-inversions.
Kasraoui's theorem implies that $\stat_U$ is Mahonian on $\Sn$; its
one-variable distribution therefore cannot distinguish the relations
in $\En$.  In this paper, we study the bivariate
polynomial
\[
 A_U^n(t,q)=\sum_{\pi\in\Sn}
 t^{\des_U(\pi)}q^{\stat_U(\pi)}.
\]
For $U,V\in\En$, we say that $U$ is \emph{equivalent} to $V$, denoted
by $U\sim V$, if $A_U^n(t,q)=A_V^n(t,q)$.

We call the elements of $\En$ \emph{threshold relations}.
They admit a convenient representation by threshold words.
For $U\in\En$ and $1\le j\le n$, let
\[
 S_j(U)=\{x\in[n]:x\,U\,j\}.
\]
Since $U\subseteq {>}$, we have
$S_j(U)\subseteq\{j+1,\ldots,n\}$, and
\eqref{eq:upward-closed} makes this set either empty or a terminal
interval.  Define
\[
 g_j=\begin{cases}
       \min S_j(U),&S_j(U)\ne\varnothing,\\
       \infty,&S_j(U)=\varnothing.
      \end{cases}
\]
Then we get a word
$g_U=(g_1,\ldots,g_n)$ over $\{2,\ldots,n\}\cup\{\infty\}$ satisfying
\[
 g_j\in\{j+1,j+2,\ldots,n\}\cup\{\infty\}
 \qquad(1\le j\le n).
\]
We call any word satisfying these coordinate conditions a
\emph{valid threshold word} of length $n$, and denote the set of all
such words by $\mathcal W_n$.  Conversely, a word
$g=(g_1,\ldots,g_n)\in\mathcal W_n$ defines a relation $U_g$ by
\[
 x\,U_g\,j\quad\Longleftrightarrow\quad x\ge g_j,
\]
where no integer is regarded as at least $\infty$.  The map
\[
 \theta_n:\En\longrightarrow\mathcal W_n,
 \qquad U\longmapsto g_U,
\]
is a bijection, with inverse $g\mapsto U_g$.  In particular,
\[
 |\En|=|\mathcal W_n|=\prod_{j=1}^n(n-j+1)=n!.
\]
We use capital Roman letters such as $R,U,V$ for binary relations and
lowercase letters such as $g,h,w$ for threshold words.  Through
$\theta_n$ we shall pass freely between a relation and its threshold
word whenever no confusion can arise: $g_U=\theta_n(U)$ denotes the
threshold word of $U$, whereas $U_g=\theta_n^{-1}(g)$ denotes the
relation encoded by $g$.  We shall also write
\[
 \omega(g)=\#\{j:g_j=\infty\}.
\]

The threshold encoding singles out a particularly simple family of
relations.  If $S=\{s_1<\cdots<s_k\}\subseteq\{2,\ldots,n\}$, let
$V_{n,S}$ be the relation encoded by the \emph{canonical word}
\[
 v_n(S)=(s_1,\ldots,s_k,
         \underbrace{\infty,\ldots,\infty}_{n-k}).
\]
Our first main result shows that these canonical relations form a
complete set of representatives for the equivalence classes in $\En$.

\begin{theorem}\label{thm:main}
Every relation $U\in\En$ is equivalent to a unique $V_{n,S}$, where
$S\subseteq\{2,\ldots,n\}$.
\end{theorem}

We construct the required equivalence by a recursive
deletion--insertion bijection modelled on Carlitz insertion.  For every
$U$, this bijection transforms
$(\des_U,\stat_U)$ to $(\des_{V_{n,S}},\stat_{V_{n,S}})$ for the corresponding
canonical representative $V_{n,S}$.  Because $S$ ranges over all subsets
of $\{2,\ldots,n\}$, Theorem~\ref{thm:main} gives precisely $2^{n-1}$
equivalence classes.

Several previously studied pairs of permutation statistics occur in these
classes.  For $1\le r\le n$, the class represented by
$V_{n,\{r+1,\ldots,n\}}$ contains exactly $r^{\,n-r}$ relations.
The bistatistic for its canonical member is Rawlings's pair
$(\operatorname{rdes},\operatorname{rmaj})$ of $r$-descent and
$r$-major-index statistics \cite{Rawlings1981}.
When $r<n$, the $r$ positive solutions of
$p+\ell-1=r$ give the gap--level relations studied by Liu
\cite{Liu2024}, all with the same $r$-Euler--Mahonian distribution.

The recursive insertion proof constructs the canonical representative.
The generating function gives a direct criterion in terms of the
threshold data.  Set
\begin{equation}\label{eq:parameter-definition}
 a_i(g)=i-\#\{j<i:g_j\le i\}.
\end{equation}
In particular, $a_n(g)=\omega(g)$.  We use the standard notation
\[
 [r]_q=1+q+\cdots+q^{r-1}\quad(r\ge1),\qquad [0]_q=0,
 \qquad (t;q)_n=\prod_{j=0}^{n-1}(1-tq^j).
\]
\Needspace{7\baselineskip}
Our second main result is the following generalization
of Carlitz's identity.

\begin{theorem}[Generalized Carlitz identity]
\label{thm:generalized-carlitz}
For every threshold word $g\in\mathcal W_n$,
\begin{equation}\label{eq:generalized-carlitz}
 \frac{A_{U_g}^n(t,q)}{(t;q)_{n+1}}
 =\sum_{m\ge0}t^m\prod_{i=1}^n[m+a_i(g)]_q.
\end{equation}
\end{theorem}

We shall give a direct combinatorial proof of
\eqref{eq:generalized-carlitz} using weighted barred permutations
in Section~\ref{sec:generating-function}.
The product on the right-hand side also occurs in the Garsia--Remmel
$q$-hit identity \cite{GarsiaRemmel1986,Haglund1998}.
We shall explain this connection in Section~\ref{sec:rook-theory}
by realizing threshold relations as boards and constructing an auxiliary
Ferrers board from their row lengths.
The right-hand side depends
only on the multiset of the parameters
$a_i(g)$.  Conversely, uniqueness of the resulting factorization
recovers that multiset from the distribution polynomial.  Thus
\[
 U_g\sim U_h
 \quad\Longleftrightarrow\quad
 \multiset{a_1(g),\ldots,a_n(g)}
 =
 \multiset{a_1(h),\ldots,a_n(h)}.
\]
Here $\multiset{c_1,\ldots,c_n}$ denotes the multiset of the displayed
entries.
For $U=U_g$, this complete invariant will be denoted by
\[
 I_U:=\multiset{a_1(g),\ldots,a_n(g)}.
\]

The graphical statistics here also belong to the framework of
chromatic quasisymmetric functions.  For the poset $P_U$ defined by
$y<_{P_U}x$ if and only if $x\,U\,y$, let $G_U$ be its
incomparability graph.  The closure rule \eqref{eq:upward-closed}
ensures transitivity.  Then $\des_U=\des_{P_U}$,
$\maj_U=\maj_{P_U}$, and $\inv_{\overline U}=\inv_{G_U}$.
Thus $A_U^n(t,q)$ is the specialization $A_{G_U}(q,t,q)$ of
Shareshian and Wachs's three-variable Eulerian polynomial
\cite[Sec.~9.1]{SW2016}.
The graphs $G_U$ are precisely the labelled interval graphs studied
by D'Adderio, Riccardi, and Siconolfi \cite{DRS2025}; their treatment
also uses Kasraoui's Mahonian statistic.
When $g$ is nondecreasing, $P_U$ is a natural unit interval order,
and a closely related $q$-hit interpretation is already given by
Haglund, Oh, and Yoo \cite[Sec.~6]{HOY2025}.

Our aim is to classify the joint distributions indexed by $\En$.
We give a recursive insertion proof of the classification and a
barred-permutation proof of the product formula that yields the
complete invariant.  We also construct an explicit bijection from
$\En$ to the top-justified boards in the strict upper triangle of an
$n\times n$ square, under which two relations are equivalent if and
only if their boards are rook equivalent.  The complete invariant records
the shifted roots of the factorial rook polynomial, and the canonical
relations correspond to the classical increasing representatives
of rook classes.  Known results on $q$-hit polynomials
then give symmetry and unimodality in $q$ at each fixed descent
number, and real-rootedness in $t$ for each fixed $q>0$.

The rest of the paper is organized as follows.
Section~\ref{sec:elementary-proof} proves the classification theorem by
recursive insertion.  In Section~\ref{sec:generating-function}, we
prove the product identity in Theorem~\ref{thm:generalized-carlitz}
and derive the complete invariant.  In Section~\ref{sec:rook-theory},
we identify the two classifications by a bijection and use the
$q$-hit interpretation to derive coefficient and zero properties.
Special families and further questions are discussed in
Section~\ref{sec:remarks}.

\section{An elementary proof of the classification theorem}
\label{sec:elementary-proof}

We prove that every relation has a canonical representative by
induction on $n$, using two Carlitz-type insertion algorithms.
First, largest-letter
insertion shows that valid rearrangements of a threshold word give
equivalent relations, so we may assume that the word is nondecreasing.
Next, the induction hypothesis and the same insertion algorithm reduce
the problem to words of the form
\[
 (r_1,\ldots,r_t,n^\ell,\infty^e),
 \qquad r_1<\cdots<r_t<n,\quad \ell\ge2,\quad e\ge1.
\]
Here $a^r$ denotes a block of $r$ copies of $a$, with $a^0$ empty.
Finally, we use rearrangement once more and complete the induction by
inserting the second-largest letter after increasing the old maximum
by one.

The uniqueness of the canonical representative is proved separately by
recovering the canonical thresholds from the least $q$-degree occurring
at each descent number.

Both insertion operations are variants of the following classical
construction.  Let
$\pi\in\mathfrak S_{n-1}$ and put $d=\des(\pi)$.  Its
$n$ slots consist of the initial slot, the slots between consecutive
letters, and the terminal slot.  Call the terminal slot and the slots
immediately after descents \emph{stable}.  Label these $d+1$ slots from
right to left by
\[
 0,1,\ldots,d,
\]
and call all remaining slots \emph{nonstable}.  Label them from left to
right by
\[
 d+1,d+2,\ldots,n-1.
\]
Let $\pi\leftarrow_c n$ denote the permutation obtained by inserting
$n$ in the slot labelled $c$.  For example, take $\pi=4731526$ in
$\mathfrak S_7$.  Then $d=3$, and the eight slot labels, written as
subscripts in the corresponding gaps, are
\[
 {}_{\textcolor{red!70!black}{4}}\,
 4_{\textcolor{red!70!black}{5}}\,
 7_{\textcolor{green!45!black}{3}}\,
 3_{\textcolor{green!45!black}{2}}\,
 1_{\textcolor{red!70!black}{6}}\,
 5_{\textcolor{green!45!black}{1}}\,
 2_{\textcolor{red!70!black}{7}}\,
 6_{\textcolor{green!45!black}{0}}.
\]
Green labels mark stable slots and red labels mark nonstable slots.
Thus $\pi\leftarrow_3 8=47831526$ and
$\pi\leftarrow_5 8=48731526$.

Throughout the paper, $\ind_{\{P\}}$ is $1$ when $P$ holds and $0$
otherwise.

\begin{lemma}[Carlitz insertion]\label{lem:classical-carlitz}
The insertion map
\[
 \varphi_n:\mathfrak S_{n-1}\times\{0,1,\ldots,n-1\}
 \longrightarrow\mathfrak S_n,
 \qquad
 (\pi,c)\longmapsto\pi\leftarrow_c n,
\]
is a bijection satisfying
\begin{align*}
 \maj(\pi\leftarrow_c n)&=\maj(\pi)+c,\\
 \des(\pi\leftarrow_c n)
 &=\des(\pi)+\ind_{\{c>\des(\pi)\}}.
\end{align*}
\end{lemma}

This classical result is due to Carlitz \cite{Carlitz1975}.  The inverse
of $\varphi_n$ deletes $n$ and records the difference between the major indices before
and after deletion.  Thus the slot label records the major-index
increment, while its type determines whether the descent number
increases.

\subsection{Existence of canonical representatives}

We prove by induction on $n$ that every $U_g\in\En$ is equivalent to
a canonical $V_{n,S}$, and simultaneously that
\begin{equation}\label{eq:infinity-bound}
 \omega(v_n(S))\ge\omega(g).
\end{equation}

We begin with the relation-adapted version of largest-letter insertion.
For $n\ge2$ and a relation $U$ on $[n]$, write
$\check U=U\cap([n-1]\times[n-1])$ for its restriction to $[n-1]$.
If $U=U_g$, denote the threshold word of $\check U$ by $\check g$; thus
$\check U=U_{\check g}$, where
\begin{equation}\label{eq:largest-restriction}
 \check g=(\check g_1,\ldots,\check g_{n-1}),\qquad
 \check g_j=
 \begin{cases}
  g_j,&g_j<n,\\
  \infty,&g_j\in\{n,\infty\}.
 \end{cases}
\end{equation}
Let $\pi=\pi_1\cdots\pi_{n-1}\in\mathfrak S_{n-1}$,
$c\in\{0,1,\ldots,n-1\}$, and put
$d=\des_{U_{\check g}}(\pi)$.

Before choosing a labelling, consider what insertion of $n$ can do to
the graphical descent number.  If a slot has a right letter $j$, then $n$ creates
a new $U_g$-descent to $j$ exactly when $g_j<\infty$.  If the slot
splits an old $U_{\check g}$-descent, that descent disappears.  It follows
that the descent number is unchanged precisely for
\begin{enumerate}[label=\textup{(\roman*)},leftmargin=2.4em]
 \item the terminal slot;
 \item a slot immediately after a $U_{\check g}$-descent;
 \item a slot immediately before a letter $j$ with $g_j=\infty$.
\end{enumerate}
The three cases are disjoint.  We again call these slots stable.  Since
every length-$n$ threshold word has $g_n=\infty$, precisely
$\omega(g)-1$ letters of $[n-1]$ occur in case (iii).  There are
\[
 1+d+(\omega(g)-1)=d+\omega(g)
\]
of them.  Label the stable slots from right to left by
$0,\ldots,d+\omega(g)-1$, and the remaining slots from left to right by
$d+\omega(g),\ldots,n-1$.
Let $\varphi_U(\pi,c)=\pi\leftarrow_c n$ for this labelling.

\begin{lemma}[Largest-letter insertion]\label{lem:largest-insertion}
For $U=U_g\in\En$, the map
\[
 \varphi_U:\mathfrak S_{n-1}\times\{0,1,\ldots,n-1\}
 \longrightarrow\mathfrak S_n,\qquad
 (\pi,c)\longmapsto\pi\leftarrow_c n,
\]
is a bijection satisfying
\begin{align}
 \stat_{U_g}(\pi\leftarrow_c n)
 &=\stat_{U_{\check g}}(\pi)+c,
 \label{eq:largest-stat}\\
 \des_{U_g}(\pi\leftarrow_c n)
 &=\des_{U_{\check g}}(\pi)
   +\ind_{\{c\ge\des_{U_{\check g}}(\pi)+\omega(g)\}}.
 \label{eq:largest-des}
\end{align}
\end{lemma}

\begin{proof}
Deleting $n$ from the image recovers $\pi$, and the distinct slot
labels then recover $c$.  Thus the map is injective; since both sets
have cardinality $n!$, it is a bijection.  The discussion preceding
the lemma proves \eqref{eq:largest-des}, so it remains to prove
\eqref{eq:largest-stat}.

Put $\rho=\varphi_U(\pi,c)$.  Suppose the chosen slot has position
$k$, lying between
$\pi_k$ and $\pi_{k+1}$; here $k=0$ and $k=n-1$ denote the initial
and terminal slots, with the missing boundary letter omitted.  Put
\[
 \iota_k:=\#\{r:k<r\le n-1,\ g_{\pi_r}=\infty\},
 \qquad
 \nu_k:=\#\{r:k<r<n-1,\ r\in\Des_{U_{\check g}}(\pi)\}.
\]
Thus $\iota_k$ counts the new complementary inversions involving $n$,
and $\nu_k$ counts the old descents strictly to the right.  In
particular,
\[
 \inv_{\overline{U_g}}(\rho)
 -\inv_{\overline{U_{\check g}}}(\pi)=\iota_k.
\]
The descents counted by $\nu_k$ move one
position to the right.  An old descent at slot $k$, if present, is
removed, and a new descent is created at position $k+1$ precisely when
the right letter has finite threshold.  Hence
\begin{equation}\label{eq:largest-raw}
 \begin{aligned}
 \gamma_k
 &:=\stat_{U_g}(\rho)-\stat_{U_{\check g}}(\pi)\\
 &=\iota_k+\nu_k
 -k\ind_{\{k\in\Des_{U_{\check g}}(\pi)\}}
 +(k+1)\ind_{\{k<n-1,\ g_{\pi_{k+1}}<\infty\}}.
 \end{aligned}
\end{equation}

The terminal slot has increment $0$.  For $k<n-1$, the stable
slots strictly to its right are the terminal slot, the old descent
slots counted by $\nu_k$, and the slots before infinite-threshold
letters, excluding the chosen slot.  Their number is
\[
 \iota_k+\nu_k+1-\ind_{\{g_{\pi_{k+1}}=\infty\}}.
\]
Equation~\eqref{eq:largest-raw} equals this number for a stable slot
and this number plus $k$ for a nonstable slot.  In the latter case,
adding the $k$ slots to the left counts all $d+\omega(g)$ stable
slots and the nonstable slots strictly to the left.
Thus $\gamma_k$ is exactly the assigned label $c$.

\end{proof}

For example, take the same permutation $\pi=4731526$ as above and let
\[
 g=(3,6,4,5,7,\infty,\infty,\infty).
\]
Here $d=\des_{U_{\check g}}(\pi)=2$ and $\omega(g)=3$, so there
are five stable slots.  The labelled permutation is
\[
 {}_{\textcolor{red!70!black}{5}}\,
 4_{\textcolor{green!45!black}{4}}\,
 7_{\textcolor{green!45!black}{3}}\,
 3_{\textcolor{green!45!black}{2}}\,
 1_{\textcolor{red!70!black}{6}}\,
 5_{\textcolor{red!70!black}{7}}\,
 2_{\textcolor{green!45!black}{1}}\,
 6_{\textcolor{green!45!black}{0}}.
\]
Thus $\pi\leftarrow_2 8=47381526$ and
$\pi\leftarrow_5 8=84731526$.  Since
$\stat_{U_{\check g}}(\pi)=9$, their
$(\des_{U_g},\stat_{U_g})$-values are $(2,11)$ and $(3,14)$,
respectively: the first insertion is stable, while the second
increases the descent number by one.

The two increments depend only on the lower descent number, the label
$c$, and $\omega(g)$.  Thus equivalent lower-rank relations remain
equivalent after insertion whenever these parameters agree.  We shall
also use this observation when the lower-rank relations are not
obtained by deleting the largest letter.

\begin{proposition}\label{prop:general-lifting}
Let $n\ge2$, $U,V\in\En$, and $U^*,V^*\in\mathcal E_{n-1}$, with
$U^*\sim V^*$.  Suppose that, for some positive integer $a$,
there are bijections
\[
 \varphi_{[U,U^*]},\varphi_{[V,V^*]}:
 \mathfrak S_{n-1}\times\{0,1,\ldots,n-1\}
 \longrightarrow\mathfrak S_n
\]
such that, for $(R,R^*)=(U,U^*)$ or $(V,V^*)$,
\begin{align*}
 \des_R(\varphi_{[R,R^*]}(\pi,c))
 &=\des_{R^*}(\pi)+\ind_{\{c\ge\des_{R^*}(\pi)+a\}},\\
 \stat_R(\varphi_{[R,R^*]}(\pi,c))&=\stat_{R^*}(\pi)+c.
\end{align*}
Then $U\sim V$.
\end{proposition}

\begin{proof}
Since $U^*\sim V^*$ means equality of the joint distributions, there
is a bijection $\psi$ of $\mathfrak S_{n-1}$ satisfying
\[
 (\des_{V^*}(\psi(\pi)),\stat_{V^*}(\psi(\pi)))
 =(\des_{U^*}(\pi),\stat_{U^*}(\pi)).
\]
Then
\[
 \Phi=\varphi_{[V,V^*]}\circ(\psi\times\mathrm{id})
       \circ\varphi_{[U,U^*]}^{-1}
\]
is a bijection of $\Sn$, where $\mathrm{id}$ is the identity map on
$\{0,\ldots,n-1\}$ and
$(\psi\times\mathrm{id})(\pi,c)=(\psi(\pi),c)$.
For $\sigma\in\Sn$, write
$(\pi,c)=\varphi_{[U,U^*]}^{-1}(\sigma)$, so that
$\Phi(\sigma)=\varphi_{[V,V^*]}(\psi(\pi),c)$.  We have
\begin{align*}
 &(\des_U(\sigma),\stat_U(\sigma))\\
 &\quad=\bigl(\des_{U^*}(\pi)
       +\ind_{\{c\ge\des_{U^*}(\pi)+a\}},
       \stat_{U^*}(\pi)+c\bigr)\\
 &\quad=\bigl(\des_{V^*}(\psi(\pi))
       +\ind_{\{c\ge\des_{V^*}(\psi(\pi))+a\}},
       \stat_{V^*}(\psi(\pi))+c\bigr)\\
 &\quad=(\des_V(\Phi(\sigma)),\stat_V(\Phi(\sigma))).\qedhere
\end{align*}
\end{proof}

The insertion formulas also give a recurrence for the coefficients
of $t$.  For $R\in\mathcal E_n$, write
\[
 A_{R,k}^n(q):=[t^k]A_R^n(t,q),
\]
with $A_{R,k}^n(q)=0$ for $k<0$ or $k\ge n$.  For a threshold word
$g\in\mathcal W_n$, we abbreviate $A_{U_g,k}^n(q)$ to $A_{g,k}^n(q)$.
Under the hypotheses of Proposition~\ref{prop:general-lifting},
for $(R,R^*)=(U,U^*)$ or $(V,V^*)$ and $0\le k\le n-1$,
\[
 \begin{aligned}
 A_{R,k}^n(q)
 &=[\min\{n,k+a\}]_q A_{R^*,k}^{n-1}(q)\\
 &\quad+q^{k+a-1}
   [\max\{n-k-a+1,0\}]_q A_{R^*,k-1}^{n-1}(q).
 \end{aligned}
\]
The first term comes from lower-rank permutations with $k$ descents
and labels $c<k+a$; the second comes from those with $k-1$
descents and labels $c\ge k+a-1$.  In both cases the available
labels lie in $\{0,\ldots,n-1\}$, which accounts for the truncations.

For largest-letter insertion,
$\varphi_{[U,\check U]}=\varphi_U$ and $a=\omega(g_U)$.
If $U=U_g$ and $e=\omega(g)$, Lemma~\ref{lem:largest-insertion}
therefore gives the simpler recurrence
\[
 \begin{aligned}
 A_{g,k}^n(q)
 &=[k+e]_q A_{\check g,k}^{n-1}(q)\\
 &\quad+q^{k+e-1}[n-k-e+1]_q A_{\check g,k-1}^{n-1}(q),
 \qquad 0\le k\le n-e.
 \end{aligned}
\]
The remaining coefficients vanish, since only $n-e$ target letters
have finite thresholds.  In particular, the lower-rank distribution
and $\omega(g)$ determine the distribution at rank $n$, as stated
in the following corollary.

\begin{corollary}\label{cor:lifting}
Let $g$ and $h$ be threshold words of length $n\ge2$.  If
$U_{\check g}\sim U_{\check h}$ and $\omega(g)=\omega(h)$, then $U_g\sim U_h$.
\end{corollary}

\begin{proof}
Use the bijections of Lemma~\ref{lem:largest-insertion} in
Proposition~\ref{prop:general-lifting}, with lower-rank relations
$U_{\check g},U_{\check h}$ and
$a=\omega(g)=\omega(h)$.
\end{proof}

By Corollary~\ref{cor:lifting} and induction on $n$, we obtain the
following rearrangement principle.

\begin{proposition}\label{prop:rearranging}
Suppose that $g$ and $h$ are valid threshold words of length $n$.  If
there exists $\sigma\in\mathfrak S_{n-1}$ such that
\[
 h=(g_{\sigma(1)},\ldots,g_{\sigma(n-1)},\infty),
\]
then $U_g\sim U_h$.
\end{proposition}

\begin{proof}
We argue by induction on $n$.  The case
$n=1$ is immediate, so assume $n\ge2$.  Both words have $\infty$ in
their last coordinate.
Under \eqref{eq:largest-restriction}, remove one such final entry and
replace every remaining $n$ by $\infty$.  The resulting words $\check g$
and $\check h$ again differ only by a permutation of their first
$n-2$ coordinates, so they are equivalent by induction.
Since $\omega(g)=\omega(h)$, Corollary~\ref{cor:lifting} completes the lift.
\end{proof}

The nondecreasing rearrangement $g^\uparrow=(b_1,\ldots,b_n)$ of a
threshold word, with $\infty$ placed after all finite entries, is again
valid.  Indeed, if $b_i\le i$, then $g$ has at least $i$ entries
$g_j\le i$.  But this is possible only for $j<i$, so there are at
most $i-1$ such entries, a contradiction.  Consequently, every
equivalence class contains at least one relation encoded by a nondecreasing
threshold word.  It is not hard to see that the nondecreasing valid
threshold words of length $n$ are counted by the Catalan number
$C_n=\frac{1}{n+1}\binom{2n}{n}$.  Thus the rearrangement step reduces
the $n!$ relations in $\mathcal E_n$ to $C_n$ representatives.
Next, we reduce this family further: it is enough to
consider relations encoded by nondecreasing threshold words for which
deleting all entries equal to $n$ or $\infty$ leaves a strictly
increasing sequence.

We now return to the construction of a canonical representative.
The case $n=1$ is
immediate.  Assume that every relation in $\mathcal E_{n-1}$ has a
canonical representative satisfying \eqref{eq:infinity-bound}.
Let $g\in\mathcal W_n$ be nondecreasing and put $e=\omega(g)$.
We shall show that $U_g$ is equivalent either to a canonical relation
or to one encoded by a word of the form
\begin{equation}\label{eq:terminal-word}
 h=(r_1,\ldots,r_t,
    \underbrace{n,\ldots,n}_{\ell},
    \underbrace{\infty,\ldots,\infty}_{e}),
 \qquad r_1<\cdots<r_t<n,\quad \ell\ge2.
\end{equation}
By the inductive hypothesis,
\[
 U_{\check g}\sim V_{n-1,S},\qquad
 S=\{s_1<\cdots<s_k\}\subseteq\{2,\ldots,n-1\}.
\]
Put
\[
 r=\omega(v_{n-1}(S))=n-1-k.
\]
Let
\[
 \ell:=r-e+1.
\]
The hypothesis also gives $r\ge\omega(\check g)$.  Restriction deletes
the final $\infty$ but may also turn thresholds equal to $n$ into
$\infty$, so $\omega(\check g)\ge e-1$.  Thus $\ell\ge0$.

The canonical word $v_{n-1}(S)$ contains $r$ infinite entries.  To lift it to
size $n$ while ending with exactly $e$ infinite entries, keep $e-1$ of
the old infinite entries infinite, turn the remaining $r-e+1$ into
thresholds equal to $n$, and append the final $\infty$.  This gives
\[
 h=(s_1,\ldots,s_k,
   \underbrace{n,\ldots,n}_{\ell},
   \underbrace{\infty,\ldots,\infty}_{e}).
\]
It is a valid threshold word of length $n$, $\check h=v_{n-1}(S)$, and
$\omega(h)=e=\omega(g)$.  Corollary~\ref{cor:lifting} therefore
gives $U_g\sim U_h$.

If $\ell=0$, then $h=v_n(S)$.  If $\ell=1$, then
$h=v_n(S\cup\{n\})$.  Only $\ell\ge2$ leaves a noncanonical
word, and it has the form \eqref{eq:terminal-word}.
We call a word of this form a \emph{terminal word}.

It remains to find a canonical representative for a terminal word
\[
 g=(r_1,\ldots,r_t,n^\ell,\infty^e),
 \qquad r_1<\cdots<r_t<n,\quad \ell\ge2,\quad e\ge1.
\]
Move one copy of $n$ to the penultimate coordinate and denote the
resulting word by $f$:
\[
 f=(r_1,\ldots,r_t,n^{\ell-1},\infty^{e-1},n,\infty).
\]
This is a valid threshold word, and
Proposition~\ref{prop:rearranging} gives $U_g\sim U_f$.
The purpose of this rearrangement is to make deletion of the
second-largest letter useful.  Delete the penultimate coordinate of
$f$ and replace every remaining threshold $n$ by $n-1$.  The
result is
\begin{equation}\label{eq:split-lower-word}
 w=(r_1,\ldots,r_t,(n-1)^{\ell-1},\infty^e)
 \in\mathcal W_{n-1}.
\end{equation}
The prefix retains its original coordinates, and every threshold
$n-1$ occurs before the final infinite entry, so $w$ is valid.
Equivalently, $U_w$ is obtained from $U_f$ by deleting the letter
$n-1$ and relabelling $n$ as $n-1$.

The reverse operation suggests the required insertion.  Given
$\pi\in\mathfrak S_{n-1}$, replace its letter $n-1$ by $n$ to obtain
$\pi^+$, and then insert a new $n-1$.  The promotion preserves all
relations between the old letters.  The pairs involving the new
letter are particularly simple:
\[
 (n-1)\,U_f\,j\ \Longleftrightarrow\ j\le t,
 \qquad
 i\,U_f\,(n-1)\ \Longleftrightarrow\ i=n
 \quad(j\in[n-1],\ i\in[n]).
\]
Thus insertion can create a descent to a letter at most $t$, or a
descent from $n$ to the new $n-1$, while removing any old descent
at the chosen slot.

As before, call a slot stable if insertion leaves the graphical descent number
unchanged.  Put
\begin{equation}\label{eq:split-parameter}
 a:=n-1-t=\ell+e-1.
\end{equation}
The next lemma gives an insertion map of the form required in
Proposition~\ref{prop:general-lifting}.

\begin{lemma}\label{lem:splitting-insertion}
Let $\pi\in\mathfrak S_{n-1}$ and $d=\des_{U_w}(\pi)$.
There are $d+a$ stable slots in $\pi^+$.  Label them from right to
left by $0,\ldots,d+a-1$, and the remaining slots from left to right
by $d+a,\ldots,n-1$.  The map
\[
 \varphi_{[U_f,U_w]}:
 \mathfrak S_{n-1}\times\{0,\ldots,n-1\}\longrightarrow\mathfrak S_n,
 \qquad
 (\pi,c)\longmapsto\pi^+\leftarrow_c(n-1),
\]
is a bijection satisfying
\begin{align}
 \stat_{U_f}(\pi^+\leftarrow_c(n-1))
 &=\stat_{U_w}(\pi)+c,
 \label{eq:split-stat}\\
 \des_{U_f}(\pi^+\leftarrow_c(n-1))
 &=\des_{U_w}(\pi)
   +\ind_{\{c\ge\des_{U_w}(\pi)+a\}}.
 \label{eq:split-des}
\end{align}
\end{lemma}

\begin{proof}
Number the slots by position $k=0,\ldots,n-1$, with slot $k$ after
the first $k$ letters of $\pi^+$.  Let $\rho^{(k)}$ be the result of
insertion in that slot, and set
\[
 \alpha_k:=\ind_{\{k>0,\ \pi_k=n-1\}},\qquad
 \beta_k:=\ind_{\{k<n-1,\ \pi_{k+1}\le t\}},\qquad
 \chi_k:=\ind_{\{k\in\Des_{U_w}(\pi)\}}.
\]
These indicators record, respectively, the new descent from $n$,
the new descent to the right letter, and the old descent removed.
Hence
\begin{equation}\label{eq:split-des-difference}
 \delta_k:=
 \des_{U_f}(\rho^{(k)})-\des_{U_w}(\pi)
 =\alpha_k+\beta_k-\chi_k.
\end{equation}
If $\chi_k=1$, then either the right letter is at most $t$ or the
left letter is the old maximum $n-1$, so $\alpha_k+\beta_k\ge1$.
If $\alpha_k=\beta_k=1$, the old maximum is followed by a letter
with finite threshold, so $\chi_k=1$.  Thus $\delta_k$ is always
$0$ or $1$.

This also describes the stable slots directly.  A slot not
immediately after $n$ is stable if it is terminal, lies immediately
before a letter greater than $t$, or splits an old $U_w$-descent.
The slot immediately after $n$ is stable precisely when it has a
right letter $j$ satisfying $t<j<t+\ell$.
To count them, sum \eqref{eq:split-des-difference} over all slots.
There is one slot immediately after $n$, there are $t$ slots before
letters at most $t$, and there are $d$ old descent slots.  Therefore
the number of nonstable slots is $1+t-d$, leaving
\[
 n-(1+t-d)=d+a
\]
stable slots.  This proves \eqref{eq:split-des} for the stated
labelling.

We next check that each label is the increment of $\stat$.
Put
\begin{align*}
 \mu_k&:=\#\{i:k<i\le n-1,\ t<\pi_i<n-1\},\\
 \nu_k&:=\#\{r:k<r<n-1,\ r\in\Des_{U_w}(\pi)\}.
\end{align*}
The new complementary inversions join the inserted $n-1$ to the
letters counted by $\mu_k$.  The old descents strictly to its
right contribute $\nu_k$ to the major-index increment, while the
removed and new descents contribute
$-k\chi_k+k\alpha_k+(k+1)\beta_k$.  Consequently,
\begin{equation}\label{eq:split-raw}
 \begin{aligned}
 \gamma_k
 &:=\stat_{U_f}(\rho^{(k)})-\stat_{U_w}(\pi)\\
 &=\mu_k+\nu_k-k\chi_k+k\alpha_k+(k+1)\beta_k\\
 &=\mu_k+\nu_k+\beta_k+k\delta_k.
 \end{aligned}
\end{equation}

We claim that $\mu_k+\nu_k+\beta_k$ counts the stable slots strictly
to the right of slot $k$.  For $k=n-1$, both quantities are zero.
Otherwise, count the $n-1-k$ letters
$\pi_{k+1},\ldots,\pi_{n-1}$ in four disjoint groups.
The letters strictly between $t$ and $n-1$ are counted by $\mu_k$.
The letters at most $t$ other than the immediate right letter
$\pi_{k+1}$ are counted by $\sum_{u>k}\beta_u$, and the old maximum
$n-1$, if present, is counted by $\sum_{u>k}\alpha_u$.
Finally, $\beta_k$ counts the immediate right letter when it is at
most $t$.  Thus, with all sums over $k<u\le n-1$,
\begin{align*}
 n-1-k
 &=\mu_k+\beta_k+\sum_{u>k}(\alpha_u+\beta_u)\\
 &=\mu_k+\beta_k+\sum_{u>k}\delta_u+\nu_k,
\end{align*}
where the second equality uses \eqref{eq:split-des-difference} and
$\sum_{u>k}\chi_u=\nu_k$.  There are also $n-1-k$ slots strictly
to the right of slot $k$, and $\sum_{u>k}\delta_u$ counts the
nonstable ones.  Subtracting gives the claim:
\[
 \mu_k+\nu_k+\beta_k
 =n-1-k-\sum_{u>k}\delta_u
 =\#\{u>k:\delta_u=0\}.
\]
For a stable slot, \eqref{eq:split-raw} is therefore exactly its
right-to-left label.  For a nonstable slot, the additional term is
$k$, the number of slots to its left.  Adding these to the stable
slots on its right counts all $d+a$ stable slots and the nonstable
slots on its left.  Thus in this case
\[
 \gamma_k=d+a+\#\{u<k:\delta_u=1\},
\]
which is again the assigned label.  This proves \eqref{eq:split-stat}.

Finally, the map is invertible: delete $n-1$ from the image and
replace $n$ by $n-1$ to recover $\pi$.  The deleted slot then
recovers its label $c$, equivalently the statistic difference in
\eqref{eq:split-stat}.
\end{proof}

For example, use $\pi=4731526$ again, now with
\begin{align*}
 g&=(3,6,8,8,8,\infty,\infty,\infty),\\
 f&=(3,6,8,8,\infty,\infty,8,\infty),\\
 w&=(3,6,7,7,\infty,\infty,\infty).
\end{align*}
Here $d=2$ and $a=5$.  After replacing $7$ by $8$, the labelled
word is
\[
 {}_{\textcolor{green!45!black}{6}}\,
 4_{\textcolor{green!45!black}{5}}\,
 8_{\textcolor{green!45!black}{4}}\,
 3_{\textcolor{green!45!black}{3}}\,
 1_{\textcolor{green!45!black}{2}}\,
 5_{\textcolor{red!70!black}{7}}\,
 2_{\textcolor{green!45!black}{1}}\,
 6_{\textcolor{green!45!black}{0}}.
\]
Inserting $7$ at label $2$ gives $48317526$ and preserves the
descent number; inserting it at label $7$ gives $48315726$ and
increases the descent number by one.  Since $\stat_{U_w}(\pi)=11$,
the two images have $(\des_{U_f},\stat_{U_f})$-values $(2,13)$ and
$(3,18)$, respectively.

We can now use the induction hypothesis to choose
$S\subseteq\{2,\ldots,n-1\}$ with $U_w\sim V_{n-1,S}$.
To apply Proposition~\ref{prop:general-lifting}, we need a canonical
relation on $[n]$ whose restriction is $V_{n-1,S}$ and whose
largest-letter insertion uses the same parameter $a$.
The following elementary descent bounds give the information needed
to make this choice.

\begin{samepage}
\begin{lemma}\label{lem:maximum-descents}
Let $n\ge2$.
\begin{enumerate}[label=\textup{(\roman*)},leftmargin=2.3em]
 \item For $S\subseteq\{2,\ldots,n\}$,
 \[
  \max_{\pi\in\Sn}\des_{V_{n,S}}(\pi)=|S|.
 \]
 \item If
 \[
  g=(s_1,\ldots,s_t,n^\ell,\infty,\ldots,\infty)
    \in\mathcal W_n,
  \qquad s_1<\cdots<s_t\mathrel{\rev{\le}} n,\quad \ell\ge0,
 \]
 where the prefix is allowed to be empty,
 then
 \[
  t\le\max_{\pi\in\Sn}\des_{U_g}(\pi)\le t+1.
 \]
\end{enumerate}
\end{lemma}
\end{samepage}

\begin{proof}
Write $S=\{s_1<\cdots<s_k\}$.  Only the first $k$ target letters
have finite thresholds in $v_n(S)$, so the maximum in (i) is at most
$k$.  A letter $\pi_i$ is called a \emph{$U$-descent top} of $\pi$
if $i\in\Des_U(\pi)$.  To attain the bound, we construct a permutation
whose set of $V_{n,S}$-descent tops is exactly $S$.
Consider the edges $s_i\to i$ for $1\le i\le k$.
Their initial vertices are distinct, as are their terminal vertices,
and every edge decreases in value.  They therefore form disjoint
directed paths.  Listing the vertices of each path consecutively,
together with the unused letters, gives the desired permutation:
each $s_i$ is a $V_{n,S}$-descent top, and the upper bound excludes
any others.
For example, when $n=8$ and $S=\{2,4,6,8\}$, the paths are
$8\to4\to2\to1$ and $6\to3$, with unused letters $5$ and $7$.
Their concatenation gives $84216357$, whose set of $V_{8,S}$-descent
tops is $\{2,4,6,8\}=S$.

The same argument applied to the edges $s_i\to i$ for
$1\le i\le t$ proves the lower bound in (ii).
For the upper bound, at most $t$ descents can end in the first $t$
target letters.  Every other finite threshold of $g$ is $n$,
so at most one further descent is possible: it must begin with the
unique letter $n$.  This proves both bounds, including when
the prefix is empty or its last entry is $n$.
\end{proof}

Apply these bounds at rank $n-1$ to the word $w$ in
\eqref{eq:split-lower-word}, including the possible case $r_t=n-1$.
Since $U_w\sim V_{n-1,S}$ and equivalence preserves the maximum
descent number, part (i) gives $t\le |S|\le t+1$.
Recall from \eqref{eq:split-parameter} that $a=n-(t+1)$.
The largest-letter insertion parameter for $V_{n,T}$ is
$\omega(v_n(T))=n-|T|$, so we need $|T|=t+1$.
Since $n\notin S$, exactly one of $S$ and
$S\cup\{n\}$ has $t+1$ elements; denote it by $T$.
Then
\begin{equation}\label{eq:matching-infinity-count}
 \check V_{n,T}=V_{n-1,S},\qquad
 \omega(v_n(T))=n-(t+1)=a.
\end{equation}
We now have both insertion maps needed in
Proposition~\ref{prop:general-lifting}: the map
$\varphi_{[U_f,U_w]}$ of
Lemma~\ref{lem:splitting-insertion}, and the largest-letter insertion
map
\[
 \varphi_{[V_{n,T},V_{n-1,S}]}=\varphi_{V_{n,T}}
\]
of Lemma~\ref{lem:largest-insertion}.
Their lower-rank relations are equivalent, and
\eqref{eq:matching-infinity-count} makes their parameters equal to
$a$.  Proposition~\ref{prop:general-lifting} therefore yields
\[
 U_g\sim U_f\sim V_{n,T}.
\]
Concretely, given $\rho\in\Sn$, delete $n-1$ and relabel $n$ as
$n-1$ to obtain $\pi\in\mathfrak S_{n-1}$.  At this step, record
\[
 c:=\stat_{U_f}(\rho)-\stat_{U_w}(\pi).
\]
By Lemma~\ref{lem:splitting-insertion}, $c$ is the label of the
deleted slot, so $(\pi,c)=\varphi_{[U_f,U_w]}^{-1}(\rho)$.
Next apply a lower-rank bijection preserving the two statistics
from $U_w$ to $V_{n-1,S}$, and denote its image by $\tau$.
Finally, insert $n$ into $\tau$ at the slot labelled $c$, obtaining
\[
 \sigma=\varphi_{V_{n,T}}(\tau,c).
\]
The lower descent numbers agree, and both insertions have parameter
$a$, so the label $c$ is stable in one insertion exactly when it is
stable in the other.  Both insertions also increase $\stat$ by $c$.
Consequently,
\[
 (\des_{V_{n,T}}(\sigma),\stat_{V_{n,T}}(\sigma))
 =(\des_{U_f}(\rho),\stat_{U_f}(\rho)).
\]

Moreover,
\[
 \omega(v_n(T))=a=\ell+e-1\ge e=\omega(g),
\]
so the auxiliary bound \eqref{eq:infinity-bound} is preserved.
Together with the preceding reduction, this completes the induction:
every $U\in\En$ has a canonical representative satisfying
\eqref{eq:infinity-bound}.

\subsection{Uniqueness}

The construction above shows that every equivalence class contains at
least one canonical relation.  To prove that it contains no more than
one, it is enough to show that the polynomial $A_{V_{n,S}}^n(t,q)$
determines $S$.  The maximum descent number recovers only $|S|$; the
individual thresholds are recovered by inspecting the least possible
statistic value at each descent degree.  Define
\[
 \mu_j(U)=\min\{a:[t^jq^a]A_U^n(t,q)\ne0\},
\]
with $\mu_j(U)=\infty$ when no permutation has $j$ $U$-descents.

\begin{proposition}[Separation of the canonical words]
\label{prop:canonical-separation}
Let $S=\{s_1<\cdots<s_k\}\subseteq\{2,\ldots,n\}$.  Then
\[
 \mu_0(V_{n,S})=0,\qquad
 \mu_j(V_{n,S})=\sum_{i=1}^j(s_i-1)\quad(1\le j\le k),
 \qquad
 \mu_j(V_{n,S})=\infty\quad(j>k).
\]
Consequently $V_{n,S}\sim V_{n,T}$ implies $S=T$.
\end{proposition}

\begin{proof}
We induct on $n$.  The claim is immediate for $n=1$, so assume
$n\ge2$.  Put $S'=S\setminus\{n\}$ and let
$r=\omega(v_n(S))=n-k$.  The identity permutation gives $\mu_0(V_{n,S})=0$.
For $1\le j\le k$, Lemma~\ref{lem:largest-insertion} gives the recurrence
\begin{equation}\label{eq:minimum-recurrence}
 \mu_j(V_{n,S})=
 \min\left\{
 \mu_j(V_{n-1,S'}),
 \mu_{j-1}(V_{n-1,S'})+(j-1)+r
 \right\},
\end{equation}
where an unavailable alternative is interpreted as $\infty$.  The
first term comes from a stable insertion with minimum label $0$; the
second comes from the first nonstable label $(j-1)+r$.

Suppose that $1\le j\le k$ and $s_j<n$.  Then the first $j$
elements of $S'$ are $s_1,\ldots,s_j$.  Since $S$ contains
$k-j$ elements greater than $s_j$, all at most $n$, we have
\[
 s_j\le n-k+j.
\]
By induction, the stable alternative in
\eqref{eq:minimum-recurrence} is
\[
 \mu_j(V_{n-1,S'})=\sum_{i=1}^j(s_i-1),
\]
whereas the nonstable alternative satisfies
\begin{align*}
 \mu_{j-1}(V_{n-1,S'})+(j-1)+r
 &=\sum_{i=1}^{j-1}(s_i-1)+(n-k+j-1)\\
 &\ge \sum_{i=1}^{j-1}(s_i-1)+(s_j-1)\\
 &=\mu_j(V_{n-1,S'}).
\end{align*}
Thus the stable alternative attains the minimum, giving
\[
 \mu_j(V_{n,S})=\sum_{i=1}^j(s_i-1).
\]

The only remaining case is $n\in S$ and $j=k$.
Then $S'=\{s_1,\ldots,s_{k-1}\}$, so
$\mu_k(V_{n-1,S'})=\infty$ and only the nonstable alternative
remains.  Since $s_k=n$, we obtain
\begin{align*}
 \mu_k(V_{n,S})
 &=\mu_{k-1}(V_{n-1,S'})+(k-1)+r\\
 &=\sum_{i=1}^{k-1}(s_i-1)+(n-1)
 =\sum_{i=1}^k(s_i-1).
\end{align*}
Finally, Lemma~\ref{lem:maximum-descents}(i) gives
$\mu_j(V_{n,S})=\infty$ for $j>k$.

The polynomial $A_{V_{n,S}}^n$ therefore recovers $k$ and then
\[
 s_j=1+\mu_j(V_{n,S})-\mu_{j-1}(V_{n,S})
 \qquad(1\le j\le k).
\]
Thus it determines $S$.
\end{proof}

Combining the construction of canonical representatives with
Proposition~\ref{prop:canonical-separation} proves the uniqueness in
Theorem~\ref{thm:main}.  Since $S$ may be any subset of
$\{2,\ldots,n\}$, the number of classes is $2^{n-1}$.

\section{A generalized Carlitz identity and the complete invariant}
\label{sec:generating-function}

The preceding section constructs the canonical representative of each
relation in $\En$ and proves its uniqueness.  We now characterize
equivalence directly in terms of the threshold words, using the product
formula in Theorem~\ref{thm:generalized-carlitz}.

Recall the classical identity
\begin{equation}\label{eq:classical-carlitz-identity}
 \frac{\displaystyle\sum_{\pi\in\Sn}t^{\des(\pi)}q^{\maj(\pi)}}
 {(t;q)_{n+1}}
 =\sum_{m\ge0}t^m[m+1]_q^n.
\end{equation}
Usually called Carlitz's identity, it is the distinct-letter case of
MacMahon's multiset formula \cite[Art.~462, p.~211]{MacMahon1916}.
MacMahon derives that formula from bounded-partition enumeration
\cite[Arts.~454 and 462]{MacMahon1916}.  Barred permutations give a
useful reformulation of this counting principle.  The construction
with a required bar at each descent and arbitrary additional bars
appears in Gessel and Stanley's treatment of Stirling permutations
\cite[Lemma~2.2, pp.~28--29]{GesselStanley1978}; a weighted proof for
multiset permutations is given by Moynihan
\cite[Theorem~1.3.1, pp.~9--10]{Moynihan2012}.

In the ordinary permutation case, place at least one bar at each
descent and allow further bars in every gap.  Giving a bar after
position $r$ weight $tq^r$ produces the left-hand side of
\eqref{eq:classical-carlitz-identity}.  Alternatively, fix $m$ bars.
They divide the word into $m+1$ compartments, each increasing, so
assigning each letter to a compartment determines the barred
permutation.  A letter with $r$ bars to its right contributes $q^r$;
the independent choices of compartments therefore give $[m+1]_q^n$.

For a relation $U=U_g\in\En$, a compartment need only contain no
$U_g$-descent, so its letters need not be increasing.  Moreover,
complementary inversions depend on relative positions, including
those of letters in different compartments.  We therefore keep the
bars fixed and insert the letters in increasing order.  This adapts
the weighted barred-permutation argument to
$(\des_{U_g},\stat_{U_g})$; the additional task is to determine the
legal insertion positions and their weights.

Recall from \eqref{eq:parameter-definition} that
\[
 a_i(g)=i-\#\{j<i:g_j\le i\}
       =1+\#\{j<i:g_j>i\}.
\]
We shall show that, with $m$ bars fixed, insertion of $i$ contributes
$[m+a_i(g)]_q$.  This gives \eqref{eq:generalized-carlitz}; when
$U_g={>}$, all $a_i(g)$ equal $1$, recovering
\eqref{eq:classical-carlitz-identity}.

\begin{proof}[Proof of Theorem~\ref{thm:generalized-carlitz}]
Place finitely many bars, with repetitions allowed, in the $n+1$ gaps of a
permutation $\pi=\pi_1\cdots\pi_n$.  Call the resulting barred
permutation \emph{admissible} if every gap following a $U_g$-descent
contains at least one bar.  If $\beta_r$ is the number of bars after
position $r$ (with $r=0$ denoting the initial gap), assign it weight
\[
 t^{\beta_0+\cdots+\beta_n}\,
 q^{\inv_{\overline U_g}(\pi)}
 \prod_{r=0}^n q^{r\beta_r}.
\]
We prove \eqref{eq:generalized-carlitz} by computing the weight
generating function of these admissible barred permutations in two ways.

For fixed $\pi$, the mandatory bars contribute
$t^{\des_{U_g}(\pi)}q^{\maj_{U_g}(\pi)}$, while additional bars in
gap $r$ contribute the geometric series $(1-tq^r)^{-1}$.  Summing over
all bar placements therefore gives
\[
 \frac{
 t^{\des_{U_g}(\pi)}q^{\stat_{U_g}(\pi)}
 }{(t;q)_{n+1}}.
\]
Summing over $\pi\in\Sn$ gives the left-hand side of
\eqref{eq:generalized-carlitz}.

For the second enumeration, fix the number $m$ of bars.  We shall
encode admissible barred permutations by the successive slot labels
in a Carlitz-type insertion, and then count the resulting codes by
weight.  Start with the word consisting of the $m$ bars and insert
$1,2,\ldots,n$ in increasing order.  Just before inserting $i$, the
current word contains $m$ bars and $i-1$ letters, so it has $m+i$
insertion slots.  For each $j<i$ with $g_j\le i$, exactly one slot is
forbidden: the slot directly to the left of $j$.  Inserting $i$ there would make
the adjacent pair $ij$ a $U_g$-descent without a bar in its gap.
Since every existing letter is smaller than $i$, a new
$U_g$-descent must begin with $i$.  Insertion creates no new adjacency
between two existing letters, so these are precisely the forbidden
slots.  The number of legal choices is therefore
\[
 m+i-\#\{j<i:g_j\le i\}=m+a_i(g).
\]

Label the legal slots from right to left by
\[
 0,1,\ldots,m+a_i(g)-1,
\]
and let $c_i$ be the label of the chosen slot.  We claim that insertion
at this slot increases the $q$-exponent by $c_i$.  The actual increment is
\[
 \#\{\text{bars to its right}\}
 +\#\{j<i:j\text{ lies to its right and }g_j>i\}.
\]
The first term counts the bars whose positions increase by one; the
second counts the new complementary inversions involving $i$.
This increment is $0$ at the rightmost slot.  Moving left across a bar
or a letter $j$ with $g_j>i$ increases it by one.  Crossing a letter
$j$ with $g_j\le i$ leaves it unchanged, but the slot immediately to
the left of that letter is forbidden.  Hence the increments at the
legal slots, read from right to left, are precisely their labels.
Inserting $i$ at the slot labelled $c_i$ therefore multiplies the
weight by $q^{c_i}$.

To see that this procedure produces every admissible barred
permutation uniquely, delete the letters in decreasing order.
Deletion of the current maximum $i$ preserves admissibility: a new
adjacent pair $xy$ without an intervening bar can only arise from
consecutive letters $xiy$ with no bars between them.  If
$x\,U_g\,y$, then $g_y\le x<i$, so $i\,U_g\,y$, contradicting
admissibility before deletion.  Successive deletions therefore recover
the insertion slots and their labels uniquely.  We obtain a bijection
between admissible barred permutations with $m$ bars and
codes $(c_1,\ldots,c_n)$ satisfying
\[
 0\le c_i<m+a_i(g)\qquad(1\le i\le n),
\]
where $\sum_i c_i$ is the $q$-exponent.  Their $q$-enumerator is
$\prod_i[m+a_i(g)]_q$; restoring the factor $t^m$ and summing over $m$
proves the identity.
\end{proof}

The right-hand side of \eqref{eq:generalized-carlitz} depends on $g$
only through the multiset $I_{U_g}$, so equality of this multiset is
sufficient for equivalence.  To recover the multiset from the
distribution, it is enough to consider permutations with no
$U_g$-descents: setting $t=0$ gives
\begin{equation}\label{eq:zero-descent-product}
 A_{U_g}^n(0,q)=\prod_{i=1}^n[a_i(g)]_q.
\end{equation}
The following uniqueness property is an equal-length version of
Borisov, Nathanson, and Wang's result
\cite[Lemma~3, p.~129]{BorisovNathansonWang2004} for products of
$q^k-1$.  To pass between the two statements, multiply the product
equality below by $(q-1)^n$.  We include a proof for completeness.
The equal-length hypothesis is necessary, since $[1]_q=1$.

\begin{lemma}[Uniqueness of products of $q$-integers]
\label{lem:q-integer-unique}
Let $c_1,\ldots,c_n$ and $d_1,\ldots,d_n$ be positive integers.  Then
\[
 \prod_{i=1}^n[c_i]_q=\prod_{i=1}^n[d_i]_q
 \quad\Longleftrightarrow\quad
 \multiset{c_1,\ldots,c_n}
 =\multiset{d_1,\ldots,d_n}.
\]
\end{lemma}

\begin{proof}
Let $\Phi_e(q)$ denote the $e$th cyclotomic polynomial, characterized by
\[
 q^r-1=\prod_{e\mid r}\Phi_e(q).
\]
The polynomials $\Phi_e(q)$ are pairwise distinct monic irreducible
polynomials in $\mathbb Q[q]$; see, for example,
\cite[Sec.~13.6]{DummitFoote}.  Hence
\[
 [k]_q=\frac{q^k-1}{q-1}
      =\prod_{\substack{e\mid k\\e>1}}\Phi_e(q).
\]
For a list $\mathbf c=(c_1,\ldots,c_n)$, put
\[
 N_e(\mathbf c)=\#\{i:e\mid c_i\}\qquad(e\ge2).
\]
By unique factorization in $\mathbb Q[q]$, $N_e(\mathbf c)$ is exactly
the exponent of $\Phi_e(q)$ in $\prod_i[c_i]_q$.  Equality of the two
products in the statement therefore implies
$N_e(\mathbf c)=N_e(\mathbf d)$ for every $e\ge2$.

It remains to see that these numbers determine the multiset of entries.
Write
\[
 m_k(\mathbf c)=\#\{i:c_i=k\}.
\]
If $N_e(\mathbf c)=0$ for every $e\ge2$, then all $n$ entries are $1$:
an entry $c_i\ge2$ would give $N_{c_i}(\mathbf c)>0$.  Otherwise, let
\[
 M=\max\{e\ge2:N_e(\mathbf c)>0\}.
\]
Then $M$ is the largest entry of $\mathbf c$ and, because the values
$N_e$ agree, also the largest entry of $\mathbf d$.  For
$2\le k\le M$,
\[
 N_k(\mathbf c)
   =\sum_{\substack{\ell\ge1\\ \ell k\le M}}m_{\ell k}(\mathbf c),
\]
and hence
\[
 m_k(\mathbf c)
   =N_k(\mathbf c)
    -\sum_{\substack{\ell\ge2\\ \ell k\le M}}
       m_{\ell k}(\mathbf c).
\]
Starting with $k=M$ and proceeding downward, every multiplicity on the
right has a strictly larger index and has therefore already been
determined.  In this way we recover all $m_k(\mathbf c)$ for
$2\le k\le M$, and finally
\[
 m_1(\mathbf c)=n-\sum_{k=2}^{M}m_k(\mathbf c).
\]
Thus the common values $N_e(\mathbf c)=N_e(\mathbf d)$ give equal
multiplicities for every positive integer, so the two multisets agree.
The converse is immediate.
\end{proof}

\begin{theorem}[Complete invariant]\label{thm:complete-invariant}
For $U_g,U_h\in\En$,
\[
 U_g\sim U_h
 \quad\Longleftrightarrow\quad
 I_{U_g}=I_{U_h}.
\]
\end{theorem}

\begin{proof}
If the two parameter multisets agree, the products on the right of
\eqref{eq:generalized-carlitz} agree for every $m$, and hence
$A_{U_g}^n=A_{U_h}^n$.  Conversely, equality of these polynomials
implies equality of their specializations at $t=0$.
Equation~\eqref{eq:zero-descent-product} and
Lemma~\ref{lem:q-integer-unique} then recover the parameter multiset.
\end{proof}

The invariant also recovers the canonical representative explicitly.
For a canonical word, the definition of the parameters gives
\begin{equation}\label{eq:canonical-parameter}
 a_i(v_n(S))=i-|S\cap\{2,\ldots,i\}|.
\end{equation}
The sequence $(a_1(v_n(S)),\ldots,a_n(v_n(S)))$ is nondecreasing:
it starts at $1$, with increment $0$ at the positions in $S$ and
increment $1$ elsewhere.  Thus its repeated entries
recover $S$: for $2\le i\le n$, the $i$th entry equals the preceding
one exactly when $i\in S$.

Now consider an arbitrary threshold word $g$.
Because $g_j>j$, the condition $g_j\le i$ already implies $j<i$.
Taking successive differences in \eqref{eq:parameter-definition}
therefore gives
\begin{equation}\label{eq:parameter-step}
 a_1(g)=1,\qquad
 a_{i+1}(g)-a_i(g)
 =1-\#\{j:g_j=i+1\}\le1\qquad(1\le i<n).
\end{equation}
Let
\[
 b_1\le b_2\le\cdots\le b_n
\]
be the nondecreasing rearrangement of $a_1(g),\ldots,a_n(g)$.
These parameters are positive, start at $1$, and can rise by at most
one at each step, so every positive integer below an occurring value
must also occur.  Sorting therefore gives
\begin{equation}\label{eq:gapless-sorted}
 b_1=1,\qquad b_i-b_{i-1}\in\{0,1\}\quad(2\le i\le n).
\end{equation}
Consequently, this sorted sequence is the parameter sequence of the
canonical word $v_n(S(g))$, where
\[
 S(g)=\{i\in\{2,\ldots,n\}:b_i=b_{i-1}\}.
\]
In particular, $a_i(v_n(S(g)))=b_i$ for every $i$, so
\[
 I_{U_g}=I_{V_{n,S(g)}}.
\]
By Theorem~\ref{thm:complete-invariant}, $U_g\sim V_{n,S(g)}$, and more
generally
\[
 U_g\sim V_{n,S}
 \quad\Longleftrightarrow\quad
 \multiset{a_1(g),\ldots,a_n(g)}
 =
 \multiset{i-|S\cap\{2,\ldots,i\}|:1\le i\le n}.
\]
Since a canonical parameter sequence is already nondecreasing and
determines $S$, this also proves that $V_{n,S}\sim V_{n,T}$ implies
$S=T$.

The identity also gives an explicit formula for the $t$-coefficients.
Write
\[
 \qbinom{n}{j}
 =\frac{(q;q)_n}{(q;q)_j(q;q)_{n-j}}
 \qquad(0\le j\le n)
\]
for the Gaussian coefficient.  For $0\le d\le n-1$, extracting the
coefficient of $t^d$ in
\eqref{eq:generalized-carlitz} gives
\begin{equation}\label{eq:coefficient-formula}
 A_{g,d}^n(q)=
 \sum_{j=0}^d(-1)^jq^{\binom j2}
 \qbinom{n+1}{j}
 \prod_{i=1}^n[d-j+a_i(g)]_q.
\end{equation}
The same formula gives the following symmetry identities.  Put
\[
 \beta(g)=\sum_{i=1}^n a_i(g)-n.
\]

\begin{corollary}[Symmetry]\label{cor:reciprocity}
For every valid threshold word $g$ and $0\le d\le n-1$,
\begin{align}
 A_{g,d}^n(q)
 &=q^{\beta(g)+nd}A_{g,d}^n(q^{-1}),
 \label{eq:coefficient-reciprocity}\\
 A_{U_g}^n(t,q)
 &=q^{\beta(g)}A_{U_g}^n(tq^n,q^{-1}).
 \label{eq:bivariate-reciprocity}
\end{align}
In particular, every nonzero $A_{g,d}^n(q)$ has symmetric coefficients.
\end{corollary}

\begin{proof}
Use the standard reciprocal identities
\[
 [r]_{q^{-1}}=q^{1-r}[r]_q,
 \qquad
 \genfrac{[}{]}{0pt}{}{n}{j}_{q^{-1}}
 =q^{-j(n-j)}\qbinom{n}{j}.
\]
After $q$ is replaced by $q^{-1}$ in
\eqref{eq:coefficient-formula}, the total exponent contributed by the
reciprocal identities in its $j$th summand is
\[
 -\binom j2-j(n+1-j)
 +\sum_{i=1}^n\bigl(1-d+j-a_i(g)\bigr)
 =\binom j2-\beta(g)-nd.
\]
This proves
\eqref{eq:coefficient-reciprocity}; summing over $d$ gives
\eqref{eq:bivariate-reciprocity}.
\end{proof}

\begin{remark}
For $U={>}$, Corollary~\ref{cor:reciprocity} reduces to the classical
symmetry of the major-index distribution at fixed descent number,
which follows from the reverse-complement involution on $\Sn$:
\[
 \pi_1\cdots\pi_n\longmapsto
 (n+1-\pi_n)\cdots(n+1-\pi_1).
\]
Section~\ref{sec:rook-theory} identifies the symmetry in
Corollary~\ref{cor:reciprocity} with the known coefficient symmetry of
$q$-hit polynomials.
\end{remark}

\section{Rook equivalence and the \texorpdfstring{$q$}{q}-hit interpretation}
\label{sec:rook-theory}

The parameters in the complete invariant have a direct interpretation
in rook theory.  We associate each threshold relation with a board
whose cells are its related pairs.  The resulting bijection identifies
equivalence of the joint distributions with rook equivalence, and
the parameters $a_i(g)-1$ become the roots of a factorial rook
polynomial.  The same row lengths then give a Ferrers board to which
the classical $q$-hit results apply.

We use matrix coordinates for an $n\times n$ square: rows are numbered
from top to bottom and columns from left to right.  A rook placement
is \emph{nonattacking} if no two rooks share a row or a column.  Let
$r_k(B)$ denote the number of nonattacking placements of $k$ rooks
in a board $B$, and write $|B|$ for the number of cells in $B$.
Two boards are \emph{rook equivalent}, written
$B\sim_{\mathrm{rook}}B'$, if their rook numbers agree for every $k$.

Let $\mathfrak B_n$ be the set of top-justified boards contained in
the strict upper triangle
\[
 \{(r,c):1\le r<c\le n\}.
\]
Thus column $c$ may contain any number of cells from $0$ to $c-1$,
and $|\mathfrak B_n|=n!$.  Define
\begin{equation}\label{eq:direct-board-map}
 \varphi:\En\longrightarrow\mathfrak B_n,\qquad
 \varphi(U)=B_U:=\{(n+1-x,n+1-y):x\,U\,y\}.
\end{equation}
Since $U\subseteq {>}$, the board $B_U$ lies in the strict upper
triangle.  The closure rule \eqref{eq:upward-closed} is equivalent
to its columns being top-justified.  Conversely, any
$B\in\mathfrak B_n$ defines a threshold relation by
$x\,U\,y$ if and only if $(n+1-x,n+1-y)\in B$.
Hence $\varphi$ is a bijection.

For $B\in\mathfrak B_n$, let
\[
 R_i(B):=\{c\in[n]:(n+1-i,c)\in B\},\qquad
 \rho_i(B):=|R_i(B)|.
\]
Thus $R_i(B)$ records the columns occupied by the $i$th row counted
from the bottom, and $\rho_i(B)$ is its length.  Since every cell
of $B$ has a cell directly above it unless it is in the top row,
\[
 R_1(B)\subseteq\cdots\subseteq R_n(B),\qquad
 0\le\rho_i(B)\le i-1.
\]
For $U=U_g$, the $i$th row from the bottom has a cell in column $n+1-j$
exactly when $i\,U\,j$.  Therefore
\begin{equation}\label{eq:board-row-parameters}
 \rho_i(B_U)=\#\{j<i:g_j\le i\}=i-a_i(g).
\end{equation}

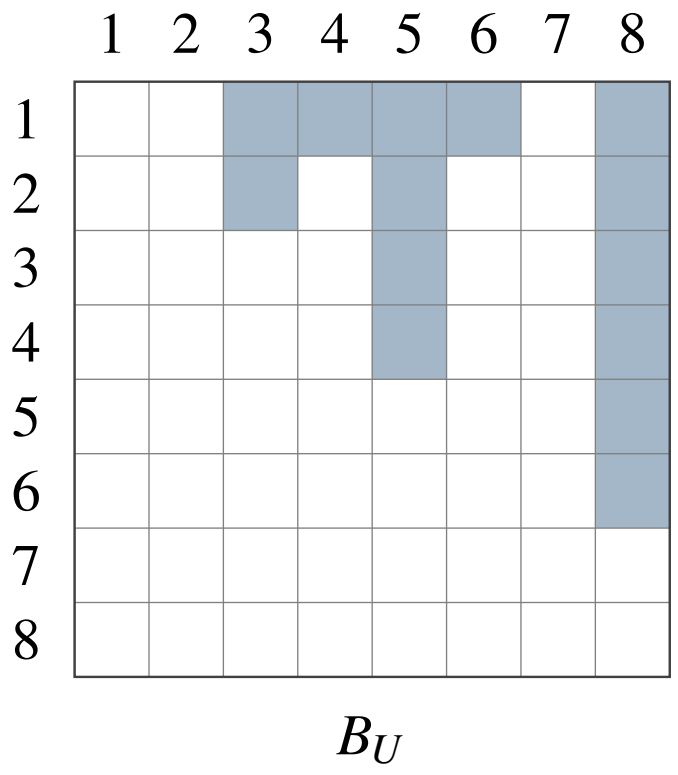
\begin{figure}[htbp]
\centering
\begingroup
\definecolor{rookOriginal}{RGB}{113,145,170}
\begin{tikzpicture}[x=14pt,y=-14pt,every node/.style={font=\small}]
  \foreach \r/\c in {1/3,1/4,1/5,1/6,1/8,2/3,2/5,2/8,
                       3/5,3/8,4/5,4/8,5/8,6/8}
    \fill[rookOriginal!65] ({\c-1},{\r-1}) rectangle (\c,\r);
  \foreach \j in {0,...,8} {
    \draw[black!50,line width=.25pt] (\j,0) -- (\j,8);
    \draw[black!50,line width=.25pt] (0,\j) -- (8,\j);
  }
  \draw[black!75,line width=.45pt] (0,0) rectangle (8,8);
  \foreach \j in {1,...,8} {
    \node at ({\j-.5},-.65) {$\j$};
    \node at (-.65,{\j-.5}) {$\j$};
  }
  \node at (4,8.85) {$B_U$};
  \node at (9.3,-.65) {$i$};
  \node at (12.6,-.65) {$R_i(B_U)$};
  \node at (17.2,-.65) {$\rho_i(B_U)$};
  \draw[black!45,line width=.25pt] (8.7,0) -- (18.2,0);
  \foreach \i/\rr/\v in {8/1/5,7/2/3,6/3/2,5/4/2,
                           4/5/1,3/6/1,2/7/0,1/8/0} {
    \node at (9.3,{\rr-.5}) {$\i$};
    \node at (17.2,{\rr-.5}) {$\v$};
  }
  \node at (12.6,.5) {$\{3,4,5,6,8\}$};
  \node at (12.6,1.5) {$\{3,5,8\}$};
  \node at (12.6,2.5) {$\{5,8\}$};
  \node at (12.6,3.5) {$\{5,8\}$};
  \node at (12.6,4.5) {$\{8\}$};
  \node at (12.6,5.5) {$\{8\}$};
  \node at (12.6,6.5) {$\varnothing$};
  \node at (12.6,7.5) {$\varnothing$};
\end{tikzpicture}
\endgroup
\caption{The board $B_U$ for $g=(3,\infty,8,5,8,7,\infty,\infty)$.
The grid uses matrix coordinates; the row sets $R_i(B_U)$ and their
sizes $\rho_i(B_U)$ are indexed from the bottom.}
\label{fig:relation-board}
\end{figure}

For example, take $n=8$ and
\begin{equation}\label{eq:rook-example-word}
 g=(3,\infty,8,5,8,7,\infty,\infty).
\end{equation}
Figure~\ref{fig:relation-board} shows $B_U$ and its nested row sets.
The column heights, from left to right, are $(0,0,2,1,4,1,0,6)$,
whereas the row lengths and parameters, indexed from the bottom, are
\[
 \begin{aligned}
 (\rho_1,\ldots,\rho_8)&=(0,0,1,1,2,2,3,5),\\
 (a_1,\ldots,a_8)&=(1,2,2,3,3,4,4,3).
 \end{aligned}
\]

To relate these parameters to rook equivalence, consider the
\emph{factorial rook polynomial} of Goldman, Joichi, and White
\cite{GoldmanJoichiWhite1975}:
\[
 F_B(z):=\sum_{k=0}^n r_k(B)\,z^{\underline{n-k}},
\]
where $z^{\underline m}:=z(z-1)\cdots(z-m+1)$ for $m\ge1$ and
$z^{\underline0}:=1$.  Since the falling factorials form a basis, two boards in
$\mathfrak B_n$ are rook equivalent if and only if their factorial
rook polynomials agree.  The nested row sets give the following
row form of their factorization theorem.  We include the short counting
argument in the present coordinates.

\begin{samepage}
\begin{proposition}[Factorial rook polynomial]
\label{prop:direct-rook-factorization}
For every $B\in\mathfrak B_n$,
\begin{equation}\label{eq:direct-rook-factorization}
 F_B(z)=\prod_{i=1}^n\bigl(z+\rho_i(B)-i+1\bigr).
\end{equation}
In particular, for $U=U_g$,
\begin{equation}\label{eq:parameter-rook-factorization}
 F_{B_U}(z)=\prod_{i=1}^n\bigl(z+1-a_i(g)\bigr).
\end{equation}
\end{proposition}
\end{samepage}

\begin{proof}
For an integer $z\ge n$, adjoin $z$ columns of height $n$ and count
nonattacking placements with one rook in each row.
Place the rooks from bottom to top.  The $i$th row has
$z+\rho_i(B)$ cells.  The inclusions among the $R_i(B)$ imply that
every column used in a lower row also meets this row.
The previous $i-1$ rooks therefore leave
$z+\rho_i(B)-i+1$ choices.
Multiplication gives the right-hand side of
\eqref{eq:direct-rook-factorization}.

Alternatively, if exactly $k$ rooks lie in $B$, their placement can
be chosen in $r_k(B)$ ways.  The remaining $n-k$ rows must use
distinct new columns, which can be assigned in
$z^{\underline{n-k}}$ ways.  Summing over $k$ gives $F_B(z)$.
The two polynomials agree for all integers $z\ge n$, so they are
identical.  Equation~\eqref{eq:parameter-rook-factorization}
follows from \eqref{eq:board-row-parameters}.
\end{proof}

\begin{theorem}[Rook-theoretic classification]
\label{thm:rook-classification}
The bijection $\varphi:\En\to\mathfrak B_n$ satisfies
\[
 U\sim V
 \quad\Longleftrightarrow\quad
 B_U\sim_{\mathrm{rook}}B_V.
\]
Under this bijection, the complete invariant is
\[
 I_U=\multiset{i-\rho_i(B_U):1\le i\le n};
\]
equivalently, it is the root multiset of $F_{B_U}$ with $1$
added to every entry.
\end{theorem}

\begin{proof}
By \eqref{eq:parameter-rook-factorization}, the factorial rook
polynomials of $B_U$ and $B_V$ agree if and only if their root
multisets agree, or equivalently if $I_U=I_V$.
Theorem~\ref{thm:complete-invariant} identifies this condition with
$U\sim V$.
\end{proof}

Thus $\varphi$ induces a bijection between the equivalence classes
in $\En$ and the rook-equivalence classes in $\mathfrak B_n$.
In particular, there are $2^{n-1}$ such rook classes, with
representatives $B_{V_{n,S}}$.

A \emph{Ferrers board} consists of top-justified columns of weakly
increasing heights, read from left to right.  The Ferrers members
of $\mathfrak B_n$ correspond under $\varphi$ to the nondecreasing
threshold words.  For a canonical relation
$V_{n,S}$, with $S=\{s_1<\cdots<s_k\}$, the positive column heights of
$B_{V_{n,S}}$ are
\[
 n+1-s_k<\cdots<n+1-s_1,
\]
preceded by $n-k$ columns of height zero.  Thus the canonical
relations correspond to the classical increasing representatives
of Foata and Sch\"utzenberger
\cite[Theorem~11]{FoataSchutzenberger1970}.

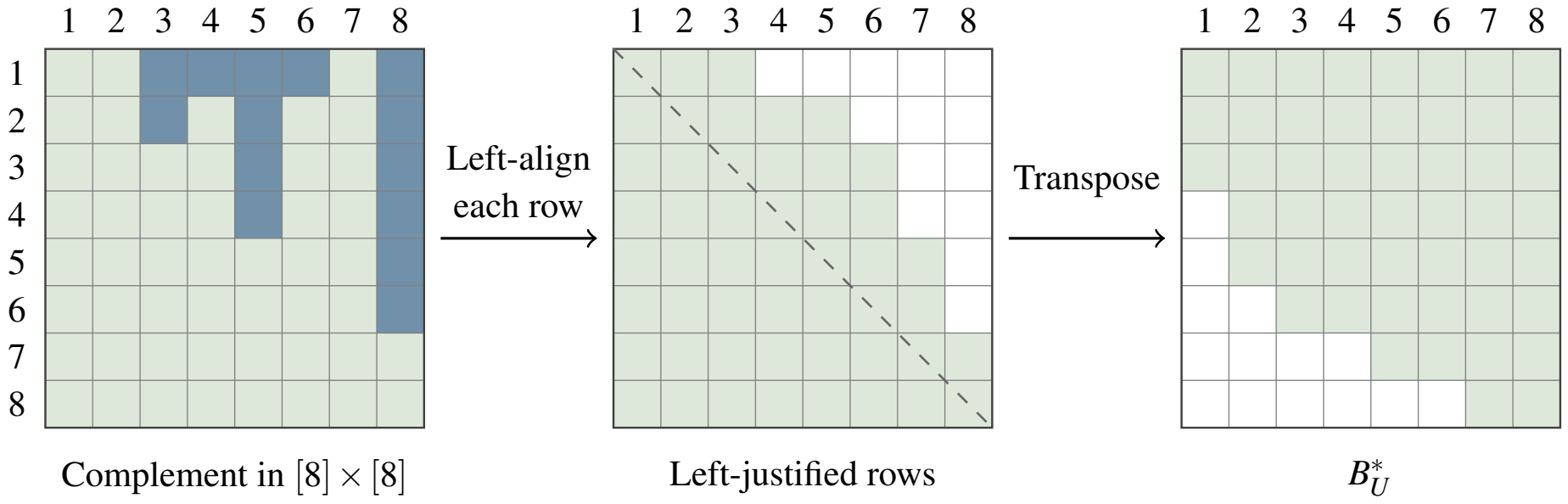
\begin{figure}[htbp]
\centering
\begingroup
\definecolor{rookOriginal}{RGB}{113,145,170}
\definecolor{rookComplement}{RGB}{221,232,218}
\begin{tikzpicture}[x=10.5pt,y=-10.5pt,
  every node/.style={font=\scriptsize}]
  % The complement is shown in light green; B_U remains dark blue.
  \fill[rookComplement] (0,0) rectangle (8,8);
  \foreach \r/\c in {1/3,1/4,1/5,1/6,1/8,2/3,2/5,2/8,
                       3/5,3/8,4/5,4/8,5/8,6/8}
    \fill[rookOriginal] ({\c-1},{\r-1}) rectangle (\c,\r);
  \foreach \j in {0,...,8} {
    \draw[black!50,line width=.25pt] (\j,0) -- (\j,8);
    \draw[black!50,line width=.25pt] (0,\j) -- (8,\j);
  }
  \draw[black!75,line width=.45pt] (0,0) rectangle (8,8);
  \foreach \j in {1,...,8} {
    \node at ({\j-.5},-.6) {$\j$};
    \node at (-.6,{\j-.5}) {$\j$};
  }
  \node[align=center] at (4,9.05) {Complement in $[8]\times[8]$};
  \draw[->,line width=.6pt] (8.35,4) -- (11.65,4);
  \node[align=center,inner sep=0pt] at (10,2.8) {Left-align\\each row};
 
  \begin{scope}[shift={(12,0)}]
    \foreach \r/\d in {1/3,2/5,3/6,4/6,5/7,6/7,7/8,8/8}
      \fill[rookComplement] (0,{\r-1}) rectangle (\d,\r);
    \foreach \j in {0,...,8} {
      \draw[black!50,line width=.25pt] (\j,0) -- (\j,8);
      \draw[black!50,line width=.25pt] (0,\j) -- (8,\j);
    }
    \draw[black!75,line width=.45pt] (0,0) rectangle (8,8);
    \draw[black!60,dashed,line width=.5pt] (0,0) -- (8,8);
    \foreach \j in {1,...,8} {
      \node at ({\j-.5},-.6) {$\j$};
    }
    \node at (4,9.05) {Left-justified rows};
  \end{scope}
  \draw[->,line width=.6pt] (20.35,4) -- (23.65,4);
  \node[align=center,inner sep=0pt] at (22,2.8) {Transpose};

  \begin{scope}[shift={(24,0)}]
    \foreach \c/\d in {1/3,2/5,3/6,4/6,5/7,6/7,7/8,8/8}
      \fill[rookComplement] ({\c-1},0) rectangle (\c,\d);
    \foreach \j in {0,...,8} {
      \draw[black!50,line width=.25pt] (\j,0) -- (\j,8);
      \draw[black!50,line width=.25pt] (0,\j) -- (8,\j);
    }
    \draw[black!75,line width=.45pt] (0,0) rectangle (8,8);
    \foreach \j in {1,...,8} {
      \node at ({\j-.5},-.6) {$\j$};
    }
    \node at (4,9.05) {$B_U^*$};
  \end{scope}
\end{tikzpicture}
\endgroup
\caption{Construction of $B_U^*$ from the board in
Figure~\ref{fig:relation-board}. In the first grid, dark cells belong
to $B_U$ and light cells form its complement. The dashed line marks
the main diagonal used for transposition.}
\label{fig:auxiliary-board}
\end{figure}

To recover the joint distribution itself from rook theory, take
the complement of $B_U$ in the full $n\times n$ square.
Move the cells in each row to the left without gaps, and transpose
the resulting board across the main diagonal.
Denote the new board by $B_U^*$.  The $i$th row from the top of the
complement becomes the $i$th column of $B_U^*$, so its height is
\begin{equation}\label{eq:auxiliary-board-heights}
 d_i:=n-\rho_{n+1-i}(B_U)\qquad(1\le i\le n).
\end{equation}
The heights $d_i$ are weakly increasing and satisfy $i\le d_i\le n$.
Thus $B_U^*$ is a Ferrers board in the full square; it contains
the diagonal, whereas the boards in $\mathfrak B_n$ do not.
Equation~\eqref{eq:board-row-parameters} gives
\begin{equation}\label{eq:qhit-parameter-correspondence}
 d_i-i+1=a_{n+1-i}(g)\qquad(U=U_g).
\end{equation}
For the word in \eqref{eq:rook-example-word}, the construction is
shown in Figure~\ref{fig:auxiliary-board}.  Here
\[
 (d_1,\ldots,d_8)=(3,5,6,6,7,7,8,8).
\]

\begin{samepage}
A placement of $n$ nonattacking rooks in the full square has a
\emph{hit} for each rook in a given board $B$ and a \emph{miss} for
each rook outside $B$.  Garsia and Remmel associate with a Ferrers
board $B$ a polynomial $Q_B(t,q)$ in which $t$ records misses.
Their Theorem~3.1 \cite{GarsiaRemmel1986} realizes it as a generating
function over these placements, with $q$ recording a
recursively constructed Mahonian statistic.  We retain their
notation $Q$, writing $B,t,d_i$ in place of their $A,x,a_i$.
For a Ferrers board with column heights $d_i\ge i$, their
identities \cite[(2.3)--(2.4)]{GarsiaRemmel1986} characterize this
polynomial by
\begin{equation}\label{eq:qhit-product}
 \frac{Q_B(t,q)}{(t;q)_{n+1}}
 =\sum_{m\ge0}t^m\prod_{i=1}^n[m+d_i-i+1]_q.
\end{equation}
\end{samepage}
In Haglund's notation \cite[(3), (21)]{Haglund1998}, its
coefficients are the \emph{$q$-hit numbers}:
\[
 Q_B(t,q)=\sum_{k=0}^n T_k(B;q)t^{n-k}.
\]
Thus $T_k(B;1)$ counts placements of $n$ nonattacking rooks in the
full square with exactly $k$ hits,
while $T_k(B;q)$ is their weighted enumerator.

\begin{theorem}[$q$-hit interpretation]
\label{thm:qhit-interpretation}
For every $U\in\En$, the Ferrers board $B_U^*$ defined by
\eqref{eq:auxiliary-board-heights} satisfies
\begin{equation}\label{eq:qhit-T-identification}
 A_U^n(t,q)=Q_{B_U^*}(t,q).
\end{equation}
Equivalently, for $U=U_g$ and $0\le d\le n-1$,
\[
 A_{g,d}^n(q)=T_{n-d}(B_U^*;q).
\]
\end{theorem}

\begin{proof}
Write $U=U_g$.  By \eqref{eq:qhit-parameter-correspondence},
\[
 \prod_{i=1}^n[m+d_i-i+1]_q
 =\prod_{i=1}^n[m+a_{n+1-i}(g)]_q
 =\prod_{i=1}^n[m+a_i(g)]_q.
\]
Comparing \eqref{eq:qhit-product} with
Theorem~\ref{thm:generalized-carlitz} proves the result.
\end{proof}

Theorem~\ref{thm:qhit-interpretation} gives a graphical-statistic
interpretation of these $q$-hit numbers: fixing $d$ graphical
descents corresponds, at the level of distributions, to fixing
$n-d$ hits on $B_U^*$.  Dworkin \cite{Dworkin1998} and Haglund
\cite{Haglund1998} gave direct rook-placement statistics for the
same numbers.  Here the weights arise instead from the graphical
major index and complementary inversions in the barred-permutation
proof of Section~\ref{sec:generating-function}.

For $U=U_g$ with nondecreasing $g$, Haglund, Oh, and Yoo
\cite[Sec.~6]{HOY2025} obtain a related interpretation through
principal specialization of chromatic symmetric functions.
Replacing $\infty$ by $n+1$ and subtracting $1$ from each threshold
gives the Hessenberg function of the natural unit interval order
$P_{U_g}$.  Let $D$ be the corresponding Dyck path and $B_D$
the Ferrers board in their construction; in our top-justified
convention, $B_D=B_U$.  The area of $D$ counts the pairs in
$\overline U_g$.  For each $i$, there are $a_i(g)-1$ such pairs
with first entry $i$, so
\[
 \operatorname{area}(D)=|\overline U_g|
 =\sum_{i=1}^n\bigl(a_i(g)-1\bigr)=\beta(g).
\]
Their $P$-descent set is
$\Des_{U_g}(\sigma)$, and their $\inv_D(\sigma^{-1})$ equals
$\inv_{\overline U_g}(\sigma)$.  Thus the statistic displayed in
\cite[(6.4)]{HOY2025} satisfies
\[
 \operatorname{stat}_{B_D}(\sigma)
 =\stat_{U_g}(\sigma)+\binom n2-n\des_{U_g}(\sigma).
\]
The principal specialization in \cite[(2.10)]{HOY2025} includes
the common factor $q^{\operatorname{area}(D)}$.
Dividing by this factor in \cite[(6.3)]{HOY2025} gives
\[
 T_d(B_U;q)=q^{\binom n2-\beta(g)-nd}A_{g,d}^n(q).
\]
Other uses of $q$-hit numbers include
the chromatic symmetric function expansions of Colmenarejo,
Morales, and Panova \cite{CMP2023} and the finite-field rook theory
of Lewis and Morales \cite{LewisMorales2020}.

We now apply Theorem~\ref{thm:qhit-interpretation} to the
coefficients and zeros of $A_U^n(t,q)$.
A nonzero polynomial $\sum_{j=\mu}^{\nu}b_jq^j$, with
$b_\mu,b_\nu\ne0$, is \emph{symmetric} if
$b_{\mu+j}=b_{\nu-j}$ for $0\le j\le\nu-\mu$, and
\emph{unimodal} if there is a $p$ with $\mu\le p\le\nu$ such that
\[
 b_\mu\le\cdots\le b_p\ge\cdots\ge b_\nu.
\]
A nonnegative sequence $(b_\mu,\ldots,b_\nu)$ is \emph{log-concave}
if $b_j^2\ge b_{j-1}b_{j+1}$ for $\mu<j<\nu$.

\begin{theorem}[Symmetry and unimodality]
\label{thm:q-shape}
For every $g\in\mathcal W_n$ and $0\le d\le n-1$,
the polynomial $A_{g,d}^n(q)$ is either zero
or has nonnegative, symmetric, unimodal coefficients.
When nonzero, its lowest and highest degrees sum to
\[
 \beta(g)+nd.
\]
\end{theorem}

\begin{proof}
Put $U=U_g$.  Equation~\eqref{eq:qhit-T-identification} gives
$A_{g,d}^n(q)=T_{n-d}(B_U^*;q)$.
Haglund's theorem \cite[Theorem~6]{Haglund1998} gives symmetry
and unimodality.  By \eqref{eq:qhit-parameter-correspondence},
\[
 |B_U^*|=\binom n2+\sum_{i=1}^n a_i(g)
       =\binom{n+1}{2}+\beta(g).
\]
For $T_k(B;q)$, Haglund's theorem gives
$|B|+n(n-k)-\binom{n+1}{2}$ as the sum of the extreme degrees.
Taking $B=B_U^*$ and $k=n-d$, this becomes
\[
 |B_U^*|+nd-\binom{n+1}{2}=\beta(g)+nd,
\]
in agreement with Corollary~\ref{cor:reciprocity}.
\end{proof}

For the descent variable, Mo's theorem
\cite[Theorem~1.5]{Mo2015} gives the following consequence.

\begin{theorem}[Real-rootedness]
\label{thm:t-real-rooted}
For every $U_g\in\En$ and every real $q>0$, $A_{U_g}^n(t,q)$,
viewed as a polynomial in $t$, has only real, nonpositive zeros.
Consequently, for fixed $q>0$, the sequence
\[
 \bigl(A_{g,0}^n(q),A_{g,1}^n(q),\ldots,A_{g,n-1}^n(q)\bigr)
\]
is log-concave and hence unimodal.
\end{theorem}

\begin{proof}
Put $U=U_g$.  By \eqref{eq:qhit-T-identification},
$A_U^n(t,q)=Q_{B_U^*}(t,q)$, with the same convention as
\cite[(1.7)]{Mo2015}.  Since $B_U^*$ is a Ferrers board, Mo's
theorem gives real-rootedness for every $q>0$.
The coefficients are nonnegative, and
\eqref{eq:zero-descent-product} gives
$A_U^n(0,q)=\prod_i[a_i(g)]_q>0$.
Thus all zeros are strictly negative, unless the polynomial is constant.
Its coefficients are therefore positive through its degree.
Newton's inequalities give log-concavity, which implies unimodality
for this positive sequence.  Appending the remaining zero
coefficients preserves both properties.
\end{proof}

\section{Final remarks and further questions}
\label{sec:remarks}

For $1\le r\le n$, consider
\[
 U^{(r)}=\{(x,y):x\ge y+r\}.
\]
Its threshold word, denoted by $g^{(r)}$, is
\[
 g^{(r)}=(r+1,r+2,\ldots,n,
   \underbrace{\infty,\ldots,\infty}_{r})
 =v_n(\{r+1,\ldots,n\}),
\]
and
\[
 a_i(g^{(r)})=\min(i,r).
\]
The pair $(\des_{U^{(r)}},\stat_{U^{(r)}})$ is Rawlings's pair
$(\operatorname{rdes},\operatorname{rmaj})$
\cite{Rawlings1981}.  Hence, for every relation $U$ whose parameter multiset is
\[
 \multiset{1,2,\ldots,r-1,
           \underbrace{r,\ldots,r}_{n-r+1}}\rev{,}
\]
the pair $(\des_U,\stat_U)$ has the same joint distribution as
$(\operatorname{rdes},\operatorname{rmaj})$.

This class has $r^{\,n-r}$ members.  To see this, first recover the
ordered parameter sequence from the displayed multiset.  Since
$a_1=1$ and $a_{i+1}\le a_i+1$, the entries $1,\ldots,r-1$, each
of which occurs only once, must appear first and in that order.
All remaining entries are $r$, so $a_i=\min(i,r)$.  By the
definition of $a_i(g)$, this is equivalent to
\[
 \#\{j:g_j\le i\}=i-a_i(g)=\max(i-r,0)
 \qquad(1\le i\le n).
\]
Thus the finite thresholds are $r+1,\ldots,n$, each occurring
once, and the other $r$ coordinates are $\infty$.
Now assign these finite values in increasing order.  When assigning
$i$ to a coordinate $j<i$, the earlier values $r+1,\ldots,i-1$
occupy $i-r-1$ of the $i-1$ eligible coordinates, leaving exactly
$r$ choices.  Multiplication over $i=r+1,\ldots,n$ gives
$r^{n-r}$, including the empty product when $r=n$.

Liu's gap--level family is contained in these equivalence classes.  Let
$p,\ell$ be positive \rev{integers} and define
\[
 U_{p,\ell}
 =\{(x,y):y\ge\ell,\ x\ge y+p\}.
\]
For $\pi\in\Sn$, put
\begin{align*}
 \operatorname{gDes}_{p,\ell}(\pi)
 &=\{i:\pi_i\ge\pi_{i+1}+p,\ \pi_{i+1}\ge\ell\},\\
 \operatorname{gdes}_{p,\ell}(\pi)
 &=|\operatorname{gDes}_{p,\ell}(\pi)|,\\
 \operatorname{gInv}_{p,\ell}(\pi)
 &=\{(i,j):i<j,\ \pi_i>\pi_j,\
       \ \pi_j<\ell\text{ or }\pi_i<\pi_j+p\},\\
 \operatorname{gmaj}_{p,\ell}(\pi)
 &=\sum_{i\in\operatorname{gDes}_{p,\ell}(\pi)}i
   +|\operatorname{gInv}_{p,\ell}(\pi)|.
\end{align*}
These are Liu's gap--level descent and major statistics
\cite{Liu2024}.  The graphical descents of $U_{p,\ell}$ are exactly
$\operatorname{gDes}_{p,\ell}(\pi)$, and an ordinary inversion lies
outside $U_{p,\ell}$ exactly when it belongs to
$\operatorname{gInv}_{p,\ell}(\pi)$.  Thus, for every $\pi\in\Sn$,
\[
 \bigl(\des_{U_{p,\ell}}(\pi),\stat_{U_{p,\ell}}(\pi)\bigr)
 =\bigl(\operatorname{gdes}_{p,\ell}(\pi),
        \operatorname{gmaj}_{p,\ell}(\pi)\bigr).
\]
If $r=p+\ell-1<n$, the finite thresholds of $U_{p,\ell}$ are
$r+1,r+2,\ldots,n$, each once.  Hence $U_{p,\ell}$ belongs to the
Rawlings $r$-class.  The $r$ positive solutions of
$p+\ell-1=r$ give $r$ distinguished relations inside the full class
of size $r^{n-r}$.
If $p+\ell-1\ge n$, then $U_{p,\ell}=\varnothing$ and the
corresponding pair is $(0,\inv)$.

The symmetry, unimodality, and real-rootedness results of
Section~\ref{sec:rook-theory} suggest two further questions.
For fixed $S$ and $d$, write
\[
 A_{v_n(S),d}^n(q)=\sum_j c_{d,j}q^j.
\]
\begingroup\emergencystretch=1em
Theorem~\ref{thm:q-shape} gives symmetry and unimodality of the
sequence $(c_{d,j})_j$, but not its log-concavity.  This is different
from the log-concavity in Theorem~\ref{thm:t-real-rooted}, which
concerns the sequence $(A_{v_n(S),d}^n(q))_d$ for fixed $q>0$.
\par\endgroup

Real-rootedness also allows us to compare the distributions associated
with $S$ and $S\cup\{r\}$, where $r\in\{2,\ldots,n\}\setminus S$.
The corresponding polynomials have degrees $|S|$ and $|S|+1$ in
$t$.
Let $\alpha_1\le\cdots\le\alpha_k$ and
$\gamma_1\le\cdots\le\gamma_{k+1}$ be the real zeros, counted with
multiplicity, of polynomials of degrees $k$ and $k+1$, respectively.
We say that the former \emph{weakly interlace} the latter if
\[
 \gamma_1\le\alpha_1\le\gamma_2\le\cdots
 \le\alpha_k\le\gamma_{k+1}.
\]
The condition is vacuous when $k=0$.

Computational evidence suggests the following conjecture.

\begin{conjecture}\label{conj:shape}
Let $S\subseteq\{2,\ldots,n\}$.
\begin{enumerate}[label=\textup{(\roman*)},leftmargin=2.4em]
 \item For every $d$ with $A_{v_n(S),d}^n(q)\ne0$, its coefficient
 sequence in $q$ is log-concave.
 \item If $T=S\cup\{r\}$ with $r\in\{2,\ldots,n\}\setminus S$, then, for every real
 $q>0$, the zeros of the lower-degree polynomial
 $A_{V_{n,S}}^n(t,q)$ weakly interlace those of $A_{V_{n,T}}^n(t,q)$.
\end{enumerate}
\end{conjecture}

For $S=\{2,\ldots,n\}$, Theorem~\ref{thm:t-real-rooted} specializes to
the MacMahon--Carlitz case treated by Savage and Visontai
\cite{SavageVisontai2015}.  The comparison between two different classes in
Conjecture~\ref{conj:shape}(ii) is not implied by real-rootedness of the
individual polynomials.

\section*{Acknowledgements}

The first author is partially supported by the National Natural
Science Foundation of China (Grant Nos. 12071383. 12471020), by the Natural Science Foundation of Chongqing (Grant No. CSTB2025NSCQ-GPX0511), and by the
Fundamental Research Funds for the Central Universities(Grant Nos. SWU-KT25017, SWU-XDJH202305).

\section*{Declaration of AI-assisted technologies}

The research reported in this paper began in early 2025, and the main results  were completed by the end of that year. During manuscript preparation, the authors used GPT-6 Astra primarily to assist with language editing and literature searches, and to help  
formulate properties and conjectures presented at the end of the paper (identifying the symmetry, unimodality, and
real-rootedness properties in Theorems~\ref{thm:q-shape}
and~\ref{thm:t-real-rooted}, and in formulating
Conjecture~\ref{conj:shape}).  The authors take
full responsibility for the content of the manuscript.

\phantomsection

\end{document}